\pdfoutput=1
\documentclass[11pt]{amsart}
\usepackage{amsmath,amssymb,amsthm,mathtools,hyperref,booktabs,longtable,array}
\usepackage{tikz}
\newtheorem{theorem}{Theorem}[section]
\newtheorem{lemma}[theorem]{Lemma}
\newtheorem{proposition}[theorem]{Proposition}
\newtheorem{corollary}[theorem]{Corollary}
\theoremstyle{definition}\newtheorem{definition}[theorem]{Definition}
\theoremstyle{remark}\newtheorem{remark}[theorem]{Remark}
\newcommand{\Oo}{\mathcal{O}}
\newcommand{\ZZ}{\mathbb{Z}}\newcommand{\QQ}{\mathbb{Q}}\newcommand{\RR}{\mathbb{R}}
\newcommand{\leanref}[1]{\texttt{#1}}
\newcommand{\pp}{\varpi}
\newcommand{\Kb}{\kappa_{\mathrm A}}
\newcommand{\refl}{\operatorname{ref}}
\newcommand{\hull}{\mathcal H}
\newcommand{\dist}{\operatorname{dist}}
\newcommand{\hEuc}{\textup{(Euc)}}
\newcommand{\hQuad}{\textup{(Quad)}}
\newcommand{\hNeg}{\textup{(Neg)}}
\newcommand{\hSq}{\textup{(Sq)}}
\title[{Reflective lattices over $\ZZ[\varphi]$ and $\ZZ[\frac{1+\sqrt{13}}2]$}]{Reflective
hyperbolic lattices of rank $3$ over $\ZZ[\varphi]$ and $\ZZ[\frac{1+\sqrt{13}}2]$}
\author{John Mcleod}
\address{Solvo.ai}
\email{john@solvo.ai}
\date{\today}
\begin{document}
\begin{abstract}
We adapt Mark's method for classifying the strongly squarefree (SSF) reflective hyperbolic
lattices of rank~$3$ to real quadratic orders $\ZZ[\theta]$ that are norm-Euclidean and have
a unit of norm~$-1$, and apply it to $\QQ(\sqrt2)$, $\QQ(\sqrt5)$ and $\QQ(\sqrt{13})$. Over
$\ZZ[\sqrt2]$ the method reproduces every lattice in Mark's list and finds two reflective
classes that the list misses. Over $\ZZ[\varphi]$, with $\varphi$ the golden ratio, there are
exactly $144$ classes, and over $\ZZ[\frac{1+\sqrt{13}}2]$ there are exactly $39$. The
classification is computer-assisted, with an exact certificate for every candidate lattice,
and the certificates are re-checked by a second, independent program. Over $\ZZ[\varphi]$ the
reflectivity certificates and the isometries within classes are also checked by the Lean
kernel; the completeness of the enumeration and the non-reflectivity certificates are not
formally verified.
\end{abstract}
\maketitle
\section{Introduction}\label{sec:01-intro}

A lattice $L$ over the ring of integers $\Oo$ of a totally real field $K$, with a quadratic
form of signature $(2,1)$ at one real place and definite at the others, is
\emph{reflective} if the subgroup $W(L)$ of $O'(L)$ generated by reflections has finite
index (Section~\ref{sec:reflgroups}). Equivalently, a chamber of $W(L)$ in the hyperbolic
plane has finite area \cite{Vinberg1972}; it is compact when $L$ is anisotropic, as are all
lattices in this paper. Nikulin classified the strongly squarefree (SSF) reflective
lattices of rank~$3$ over $\ZZ$ \cite{Nikulin2000}, and Allcock classified all rank~$3$
reflective lattices over $\ZZ$ \cite{Allcock2012Mem}. Mark extended Allcock's method to
$\ZZ[\sqrt2]$ and classified the SSF ones there \cite{Mark2018,MarkThesis}. Up to
conjugacy there are only finitely many maximal arithmetic hyperbolic reflection groups in
each dimension \cite{ABSW2008,Nikulin2007}, and in dimension~$3$ \cite{Agol2006}; see
\cite{Belolipetsky2016} for a survey. In dimension~$2$ only finitely many ground fields
occur, of bounded degree \cite{LMR2006,Maclachlan2011,Linowitz2018,Nikulin2009CRM};
$\QQ(\sqrt5)$ and $\QQ(\sqrt{13})$ do occur as ground fields of reflective lattices in
rank~$3$, by the examples of \cite{Bugaenko1984} and \cite[Thm.~6.2]{BogachevTG2023}
respectively, and by the lists of this paper. Bogachev derived geometric
constraints for classifying reflective anisotropic lattices and discussed Mark's work
\cite{BogachevTG2023}, and classified reflective lattices of rank~$4$ over $\ZZ$ and
$\ZZ[\sqrt2]$ in several settings
\cite{Bogachev2017RMS,Bogachev2019IzvJ,Bogachev2019DoklTr}.

Mark's classification over $\ZZ[\sqrt2]$ \cite{Mark2018} has
four stages, each following Allcock's over $\ZZ$. (i) By Allcock's thin-part theorem
(Theorem~\ref{thm:thin}), every compact Coxeter polygon has a short edge, a short pair or
a close pair of edges. (ii) For a lattice, the Gram matrix of the roots of such a
configuration is determined, up to finitely many choices, by \emph{good factorisations} of
the algebraic integers $4\cos^2$ of the angles involved; this gives a finite list of
configurations. (iii) Each configuration lies in finitely many SSF lattices in which its
vectors are roots, the \emph{enlargements}. (iv) The enlargements that pass Mark's
local-simplicity condition are decided reflective or not, with a walk along the boundary of
the chamber, and for $48$ hard cases by separate arguments \cite[\S4.6]{Mark2018}.
Stages (ii)--(iv) are written for $\ZZ[\sqrt2]$, and several steps use its arithmetic: the
ramified prime $2$, the angles $\pi/8$, the unit $1+\sqrt2$ of norm~$-1$.

Part~\ref{part:general} develops the four stages for any real
quadratic order $\Oo=\ZZ[\theta]$ that is norm-Euclidean and has a unit of norm $-1$ (the
hypotheses \hEuc, \hQuad{} and \hNeg{} of Section~\ref{sec:hypotheses}). A field enters the
computation only through a \emph{profile}: $(c_0,c_1)$ with $\theta^2=c_0+c_1\theta$, and a
fundamental unit. The changes from Mark's version are these.
\begin{itemize}
\item The only bound on root norms that any computation uses is that a root norm divides
  $2\det L$ (Lemma~\ref{lem:rootnorm}). Mark's three cases for the glue at a root come
  from the ramification of $2$ in $\ZZ[\sqrt2]$; when $2$ is inert there are two
  (Lemma~\ref{lem:rootglue}).
\item The parameters of a configuration at a vertex are restricted to the values
  $4\cos^2(\pi/m)$, and the parameter between the two outer edges is restricted as in
  Lemma~\ref{lem:ccprime}; no chamber is lost.
\item The candidate lattices are all lattices between the root lattice and the
  \emph{reflective hull} of the configuration roots (Section~\ref{sec:candidates}), which
  makes the candidate stage complete (Lemma~\ref{lem:hull}).
\item Reflectivity is decided not by running Vinberg's algorithm to completion but by
  exact \emph{certificates}: a compact Coxeter polygon bounded by mirrors
  (Propositions~\ref{prop:polygon} and~\ref{prop:chamber}) or an isometry of infinite order
  fixing a chamber (Proposition~\ref{prop:nonrefl}). The certificates are checked on their
  own; the search that finds them is a heuristic.
\item Allcock's analysis of $B_2$ corners is extended to rings in which $2$ is inert
  (Proposition~\ref{thm:B2}).
\end{itemize}

We treat $\QQ(\sqrt D)$ for $D=2,5,13$, with fundamental units $1+\sqrt2$,
$\varphi=\frac{1+\sqrt5}2$ and $\frac{3+\sqrt{13}}2$, all of norm $-1$. Over $\ZZ[\sqrt2]$,
run unchanged except for the field profile, the method reproduces Mark's configuration
counts and every lattice in Mark's list, and finds two classes that are not in it
(Section~\ref{sec:zsqrt2}). Over $\ZZ[\varphi]$ there are exactly $144$ similarity classes
of SSF reflective lattices of rank~$3$ (Theorem~\ref{thm:main}), and over $\ZZ[\omega]$,
$\omega=\frac{1+\sqrt{13}}2$, exactly $39$ (Theorem~\ref{thm:main13}). No classification of
rank~$3$ reflective lattices over $\QQ(\sqrt5)$ or $\QQ(\sqrt{13})$ appears in the
literature. The list over $\ZZ[\varphi]$ contains the known reflective lattices over this
ring \cite{Bugaenko1984,Guglielmetti2017,McLeod2013} and realises all twelve arithmetic
triangle groups with field $\QQ(\sqrt5)$ \cite{Takeuchi1977}.

All computation is in exact arithmetic, and every candidate lattice is decided by an
exact certificate. Section~\ref{sec:zphi-results} states which parts of the classification
are checked by the Lean kernel, which by the implementation and by an independent
re-check, and which are imported. Part~\ref{part:general}
(Sections~\ref{sec:prelim}--\ref{sec:b2}) develops the method; Part~\ref{part:special}
treats the three rings and lists open problems. The appendix gives the imported results,
the formal verification, the class lists and the code.

\part{The general method}\label{part:general}
\section{Admissible lattices over real quadratic orders}\label{sec:prelim}

\subsection{Notation}\label{sec:notation}
$K$ is a real quadratic field with ring of integers $\Oo$, and $\mathrm{id},\sigma\colon
K\to\RR$ are its embeddings. We identify $K$ with its image under $\mathrm{id}$, so
``$x>0$'' means $\mathrm{id}(x)>0$. We write $\sigma(x)$ for the conjugate; $x$ is
\emph{totally positive}, $x\gg0$, if $x>0$ and $\sigma(x)>0$. $N(x)=x\,\sigma(x)$ is the
field norm. Throughout:
\begin{itemize}
\item $\QQ(\sqrt D)$, with $D$ squarefree, is the field, and $\Oo=\ZZ[\theta]$ for a
  general order; the letter $d$ is reserved for $-\det L$ in the diagonal forms
  $\langle-d,1,1\rangle$;
\item $\varphi=\frac{1+\sqrt5}2$ is the golden ratio, $\omega=\frac{1+\sqrt{13}}2$, and over
  $\ZZ[\varphi]$, $\pp=3-\varphi$ is the prime above $5$ and $\rho=2+\varphi$;
\item $\gamma(m)=4\cos^2(\pi/m)$;
\item $U$ is the unit group of $\Oo$, $U^+$ the group of totally positive units and $U^2$
  the group of unit squares;
\item $r^2=r\cdot r$ is the norm of a vector and $r\cdot s$ the inner product;
  $e_1,e_2,e_3$ are the standard basis vectors;
\item $\dist(\cdot,\cdot)$ is hyperbolic distance;
\item $\langle a,b,c\rangle$ is the diagonal Gram matrix; the $\Oo$-span of vectors
  $x_1,\dots,x_k$ is written $\Oo x_1+\dots+\Oo x_k$.
\end{itemize}

\subsection{Lattices}\label{sec:lattices}
A \emph{lattice} is $L=(\Oo^3,G)$ with $G$ a symmetric $3\times3$ matrix over $\Oo$
and $x\cdot y=x^{\mathsf T}Gy$. It is \emph{hyperbolic} if $G$ has signature $(2,1)$ at
$\mathrm{id}$ and is definite at $\sigma$, and \emph{admissible} if moreover $G$ is
positive definite at $\sigma$; then $\det G<0<\sigma(\det G)$. The hyperbolic place is fixed to be $\mathrm{id}$: the
Galois conjugate of an admissible lattice is hyperbolic at $\sigma$, not at $\mathrm{id}$, and
is not counted separately, so all counts in this paper are up to Galois conjugation. Scaling $G$ by $c\in K^\times$
changes neither the root lines nor the reflections nor $O(L)$. We write $\det L=\det G$;
it is defined up to unit squares, since a change of basis multiplies it by $\det(g)^2$
with $\det g$ a unit. An admissible $L$ is anisotropic over $K$: if $x\in K^3$ had
$x\cdot x=0$, then $\sigma(x)^{\mathsf T}G^\sigma\sigma(x)=0$, so $x=0$ by definiteness at
$\sigma$. $L$ is \emph{primitive} if the ideal generated by the entries of $G$, its
\emph{content}, is $(1)$. Following Nikulin \cite{Nikulin2000}, $L$ is \emph{strongly
squarefree} (SSF) if the discriminant group $L^*/L$ is generated by at most
$\frac12\operatorname{rank}L$ elements over $\Oo$, that is, in rank~$3$ by one element,
and every invariant factor of $L^*/L$ is squarefree \cite[\S2.7]{Mark2018}. In rank~$3$
this says that $L^*/L\cong\Oo/(\det G)$ with $\det G$ squarefree. A squarefree determinant
forces primitivity: if $G=cG'$ with $c$ not a unit, then $c^3\mid\det G$. We classify the
SSF hyperbolic lattices up to isometry and scale, that is, up to \emph{similarity}; each
similarity class is represented by a primitive admissible lattice
(Section~\ref{sec:normalform}).

\subsection{Roots and reflection groups}\label{sec:reflgroups}
Let $L$ be admissible.

\begin{definition}[roots]\label{def:root}
A \emph{root} of $L$ is a primitive vector $r\in L$ with $r^2$ totally positive and
$2(r\cdot x)/r^2\in\Oo$ for all $x\in L$. Its \emph{reflection} is
$\refl_r(x)=x-\frac{2(r\cdot x)}{r^2}r$, an integral isometry of $L$. $W(L)$ is the group
generated by all reflections.
\end{definition}
A primitive $r$ with $r^2>0$ whose reflection preserves $L$ is a root in this sense,
because $\sigma(r^2)>0$ by definiteness at $\sigma$. If $r$ is a root and $u$ a unit, then
$ur$ is a root with the same reflection, and $(ur)^2=u^2r^2$. So when we compare roots or
their norms between lattices (the norm-ratio tables, the chamber invariant of
Lemma~\ref{lem:chamberinv}) we compare roots up to units and norms up to unit squares.
Every enumeration fixes one representative per mirror by its norm, which lies in a
fundamental domain for the action of unit squares.

At $\mathrm{id}$ the vectors $x\in\RR^3$ with $x^2<0$ form two opposite open cones. We fix
one of them, $\mathcal C^+$, and take $\mathbb H=\mathcal C^+/\RR_{>0}$ as the hyperbolic
plane; the \emph{mirror} of a root $r$ is $r^\perp\cap\mathbb H$, a geodesic. $O'(L)$ is the
group of integral isometries of $L$ that preserve $\mathcal C^+$; it has index $2$ in
$O(L)$, since $-1\in O(L)$ exchanges the two cones, and it contains $W(L)$. A
\emph{chamber} is the closure of a connected component of the complement of the mirrors in
$\mathbb H$. The mirrors are locally finite, and $W(L)$ is normal in $O'(L)$ and acts
simply transitively on the chambers \cite{Vinberg1967,Vinberg1985}, so
$O'(L)=W(L)\rtimes\operatorname{Stab}(P)$ for any chamber $P$. Hence $L$ is
\emph{reflective}, that is, $W(L)$ has finite index in $O'(L)$, if and only if
$\operatorname{Stab}(P)$ is finite, if and only if $P$ has finite area
\cite{Vinberg1972}; as $L$ is
anisotropic, this means that $P$ is a compact polygon.

\subsection{Standing hypotheses}\label{sec:hypotheses}
The general method (Part~\ref{part:general}) uses the following properties of $\Oo$.
\begin{itemize}
\item[\hEuc] $\Oo$ is norm-Euclidean. Mathematically only the consequence that $\Oo$ is a
  PID is used: lattices are free, ideals are principal, and Hermite and Smith normal forms
  over $\Oo$ exist. The Euclidean division makes them computable (extended Euclidean
  algorithm). The real quadratic norm-Euclidean fields are known
  \cite{ChatlandDavenport1950,BarnesSwinnertonDyer1952}.
\item[\hQuad] $[K:\QQ]=2$ and $\Oo=\ZZ[\theta]$ with $\theta^2=c_0+c_1\theta$. This is
  used by the restriction of scalars $\Oo^3\cong\ZZ^6$ in the root enumeration
  (Section~\ref{sec:enum}). There is a single non-trivial embedding $\sigma$, and
  $\operatorname{disc}=c_1^2+4c_0$.
\item[\hNeg] $\Oo$ has a unit of norm $-1$.
\end{itemize}
Under \hQuad, \hNeg{} is equivalent to
\begin{itemize}
\item[\hSq] every totally positive unit of $\Oo$ is a square of a unit.
\end{itemize}
Indeed, if the fundamental unit $\varepsilon>1$ has norm $-1$, a unit $\pm\varepsilon^k$
is totally positive only for even $k$ and sign $+$. If it has norm $+1$, then
$\varepsilon$ is totally positive and not a square.

\emph{Throughout this paper we assume \hEuc, \hQuad{} and \hNeg.} They hold for
$\QQ(\sqrt2)$, $\QQ(\sqrt5)$ and $\QQ(\sqrt{13})$ (Section~\ref{sec:zsqrt2} and
Propositions~\ref{prop:zphi} and~\ref{prop:zsqrt13}). Then the fundamental unit $\varepsilon>1$
has norm $-1$, every unit is $\pm\varepsilon^k$, and $U^+=U^2=\langle\varepsilon^2\rangle$.
The hypothesis \hNeg{} is used only in the normal form (Section~\ref{sec:normalform}), in counting good
factorisations and configurations modulo unit squares (Lemma~\ref{lem:goodfact} and
Section~\ref{sec:config-gram}), in the classes of root norms (Lemma~\ref{lem:enum}), in
the scaling step of Section~\ref{sec:normalform} and in Proposition~\ref{thm:B2}, which also
needs $2$ to be inert. All other results of Part~\ref{part:general} hold for every order
satisfying \hEuc{} and \hQuad.

\subsection{Generators and the normal form}\label{sec:normalform}
By \hEuc, every nonzero ideal $\mathfrak a$ has a generator, and multiplying it by $\pm1$
or $\pm\varepsilon$ makes it totally positive. The totally positive generators of
$\mathfrak a$ form one class modulo $U^+=U^2$. We call the one with
$1\le g/\sigma(g)<\varepsilon^4$ the \emph{canonical generator} of $\mathfrak a$. The same
definition applies to a fractional ideal, which is also principal, so every nonzero
fractional ideal has a canonical generator. So a totally positive element is determined modulo unit squares by its ideal.

A hyperbolic lattice that is negative definite at $\sigma$ becomes admissible after
multiplication by $\varepsilon$, as $\varepsilon>0>\sigma(\varepsilon)$, and an admissible
lattice $M$ of content $\mathfrak c$ becomes primitive and stays admissible after division
by the canonical generator of $\mathfrak c$. So every similarity class of SSF hyperbolic
lattices has a primitive admissible representative. It is unique up to isometry: if $L$
and $cL$, with $c\in K^\times$, are both primitive, admissible and SSF, then $c\in\Oo$
because $L$ is primitive and $cL$ integral, $c$ is a unit because $cL$ is primitive, and
$c\gg0$ by admissibility; so $c=u^2$ for a unit $u$ by \hSq, and $x\mapsto ux$ is an
isometry $cL\to L$. Hence similarity classes and isometry classes of these representatives
coincide, and the pipeline works with them throughout.

\begin{remark}[Division]\label{rem:rounding}
For $D\in\{2,3,5,13\}$, rounding the coordinates of $x/y$ in the basis $1,\theta$ to the
nearest integers is a Euclidean division in $\ZZ[\theta]$ \cite[\S14.7]{HardyWright}; the
implementation divides this way (Appendix~\ref{sec:code}).
\end{remark}

A field enters the computation only through its \emph{profile}: $(c_0,c_1)$ and a
fundamental unit $\varepsilon$. The values $\gamma(m)$ that lie in $\Oo$ are derived from
these (Lemma~\ref{lem:gamma}). Before any computation, the implementation checks \hEuc{}
against the list of \cite{ChatlandDavenport1950}, \hQuad, the maximality of $\ZZ[\theta]$,
the fundamentality of $\varepsilon$ and \hNeg. Facts that depend on the field (units,
residue fields) are proved in Part~\ref{part:special}. For the three
fields of this paper the profiles are $(c_0,c_1)=(2,0)$, $\varepsilon=1+\sqrt2$; $(1,1)$,
$\varepsilon=\varphi$; and $(3,1)$, $\varepsilon=1+\omega$.

\section{Root norms}\label{sec:root-norms}

Throughout, $L=(\Oo^3,G)$ is admissible.

\begin{lemma}[root norms divide $2\det L$]\label{lem:rootnorm}
Let $r$ be a root of $L$. Then $r^2\mid 2\det L$ in $\Oo$.
\end{lemma}
\begin{proof}
The vector $v=2r/r^2$ lies in $L^*$ by the root condition, and, as $r$ is primitive, the
annihilator of $v+L$ in $L^*/L$ is $\{c\in\Oo:2c\in r^2\Oo\}$. It contains $\det L$,
because $\det G\cdot G^{-1}$ is integral.
\end{proof}
This is \cite[\S2.10]{Mark2018}. It is the only bound on root norms that the computations
use: the candidate norms are all totally positive divisors of $2\det L$ modulo unit
squares.

\begin{lemma}[glue at a root]\label{lem:rootglue}
Let $r$ be a root, $M=\Oo r\oplus(r^\perp\cap L)$ and $\Gamma=L/M$. Then $\Gamma$
embeds $\Oo$-linearly in $\tfrac12\Oo r/\Oo r\cong\Oo/2\Oo$. If $2$ is inert in $\Oo$ and
$\Gamma\ne0$, then $r^2/2\in\Oo$ and $r^2/2\mid\det L$.
\end{lemma}
\begin{proof}
The embedding $x\mapsto\frac{r\cdot x}{r^2}r$ is that of \cite[\S2.10]{Mark2018}. If $2$
is inert, $\Oo/2\Oo$ is a field, so $\Gamma\ne0$ means that the image is all of
$\Oo/2\Oo$: some $x\in L$ has $y=\frac{r\cdot x}{r^2}$ with $2y\equiv1$ modulo $2$, and then
$r^2/2=yr^2-\frac{2y-1}2r^2\in\Oo$. The annihilator of $r/(r^2/2)\in L^*$ in $L^*/L$ is
$(r^2/2)$, which contains $\det L$ as in the proof of Lemma~\ref{lem:rootnorm}.
\end{proof}

\begin{remark}\label{rem:rootglue-ramified}
The hypothesis that $2$ is inert cannot be dropped. Over $\ZZ[\sqrt2]$, the lattice with
$G=\begin{psmallmatrix}2+\sqrt2&1+\sqrt2&0\\1+\sqrt2&2&0\\0&0&1-2\sqrt2\end{psmallmatrix}$
is admissible and SSF ($N(\det L)=-7$ is prime), $r=e_1$ is a root of norm $2+\sqrt2$ with
$(r\cdot e_2)/r^2=1/\sqrt2\notin\Oo$, so $\Gamma\ne0$, but $r^2/2\notin\Oo$. Mark's three
cases \cite[\S2.10]{Mark2018} come from this ramification of $2$.
\end{remark}

\section{Angles and norm ratios}\label{sec:angles}

For $x$ with $x^2>0$ we write $\hat x=x/\sqrt{x^2}$ (at $\mathrm{id}$). Two mirrors
$r^\perp,s^\perp$ of an admissible $L$ that meet in $\mathbb H$ at a corner of a chamber
make an angle $\pi/m$, with $\hat r\cdot\hat s=-\cos(\pi/m)$. Two mirrors are
ultraparallel when $(r\cdot s)^2>r^2s^2$.

\begin{lemma}[admissible angles; {\cite[Lemma~3]{Mark2018}}]\label{lem:gamma}
Assume \hQuad. If $\pi/m$ is an angle between two mirrors of $L$, then $\gamma(m)\in\Oo$,
and $m\in\{2,3,4,5,6,8,10,12\}$.
\end{lemma}
Indeed $\gamma(m)=xy$ with $x=2(r\cdot s)/r^2$ and $y=2(r\cdot s)/s^2$ in $\Oo$, and
$\gamma(m)$ generates the real subfield of $\QQ(\zeta_m)$, of degree at most $2$ exactly for
the listed $m$ (cf.\ \cite{Vinberg1967}). Which of these $m$ occur is decided exactly from
the field profile (Appendix~\ref{sec:code}). The sets are $\{2,3,4,6,8\}$ for
$\ZZ[\sqrt2]$, $\{2,3,4,5,6,10\}$ for $\ZZ[\varphi]$ and $\{2,3,4,6\}$ for $\ZZ[\omega]$
(Section~\ref{sec:zsqrt2} and Propositions~\ref{prop:zphi} and~\ref{prop:zsqrt13}).

\begin{lemma}[good factorisations; {\cite[Lemma~8]{Mark2018}}]\label{lem:goodfact}
Let $a,b$ be roots with $\mu=-\hat a\cdot\hat b>0$, and put $u=-2(a\cdot b)/b^2$,
$v=-2(a\cdot b)/a^2$. Then $u,v\in\Oo$, $uv=4\mu^2$, and the Gram matrix of $(a,b)$ is
$\frac{a^2}{2u}\begin{psmallmatrix}2u&-uv\\-uv&2v\end{psmallmatrix}$. Under \hSq{} one may
take $u,v\gg0$, by replacing $b$ with $\varepsilon b$; replacing $b$ by $\alpha b$,
$\alpha\in U^+=U^2$, replaces $(u,v)$ by $(u/\alpha,\alpha v)$, and the pairs $(u,v)$ modulo
this action correspond to the ideal factorisations $(u)(v)=(4\mu^2)$.
\end{lemma}

\begin{corollary}[norm ratios at a corner; {\cite[Table~1]{Allcock2012Mem}, \cite[Lemma~3]{Mark2018}}]\label{cor:ratio}
At a corner of angle $\pi/m$, the ratio of the two root norms is $u/v$ with
$(u)(v)=(\gamma(m))$ an ideal factorisation, and modulo unit squares it depends only on the
factorisation. If $m$ is odd, the ratio is $1$ up to unit squares, since the two mirrors
are conjugate under the dihedral group they generate.
\end{corollary}
If $2$ is inert in $\Oo$, as over $\ZZ[\varphi]$ and $\ZZ[\omega]$, then $(\gamma(4))=(2)$
is prime, so the root norms at a $\pi/4$ corner have ratio $2$ or $\frac12$ up to unit
squares, never $1$.

\section{The thin part and root configurations}\label{sec:configurations}

\subsection{Allcock's thin-part theorem}
An admissible $L$ is anisotropic, so if it is reflective its chamber is a compact
Coxeter polygon $P\subset\mathbb H$. We write $R,T,S,S',R'$ for edges of $P$ and
$r,t,s,s',r'$ for their outward roots, and
\begin{gather*}
\mu=-\hat r\cdot\hat t,\qquad\mu'=-\hat r'\cdot\hat t,\qquad\lambda=-\hat r\cdot\hat r',\\
\Kb(\mu,\mu')=\bigl(\sqrt{1+\mu}+\sqrt{1+\mu'}\bigr)^2-1 .
\end{gather*}

\begin{theorem}[{\cite[Thm.~1 and Lemmas~3--5]{Allcock2012Mem}}; imported]\label{thm:thin}
Every compact Coxeter polygon in $\mathbb H^2$ has an edge $T$ in one of the following
configurations:
\begin{enumerate}
\item \emph{short edge}: consecutive edges $R,T,R'$ with $0<\mu<1$, $0\le\mu'<1$ (so $T$ is
  orthogonal to at most one of $R,R'$), with $R$ and $R'$ not orthogonal to each other
  ($\lambda\ne0$), and $\lambda<\Kb(\mu,\mu')$ (and hence $\lambda<7$);
\item \emph{short pair}: the polygon has at least $5$ edges, and there are consecutive
  edges $R,S,T,R'$ with $S\perp R$, $S\perp T$, $1<\mu<3$, $0\le\mu'<1$ and
  $\lambda<\Kb(\mu,\mu')$ (and hence $\lambda<5+4\sqrt2$);
\item \emph{close pair}: the polygon has at least $6$ edges, and there are consecutive
  edges $R,S,T,S',R'$ with $S\perp R,T$ and $S'\perp T,R'$, $1<\mu,\mu'<3$ and
  $\lambda<\Kb(\mu,\mu')$ (and hence $\lambda<15$).
\end{enumerate}
\end{theorem}
This is \cite[Thm.~1]{Allcock2012Mem} with the bounds of \cite[Lemmas~3--5]{Allcock2012Mem};
it is pure hyperbolic geometry, and is used without formal proof
(Appendix~\ref{sec:imported}).

\subsection{Gram matrices of the configurations}\label{sec:config-gram}
By Lemma~\ref{lem:goodfact}, each pair of configuration roots gives a good factorisation,
which we take with canonical generators, one per ideal factorisation: $(A,B)$ for $(r,t)$,
with $AB=4\mu^2$; $(A',B')$ for $(r',t)$, with $A'B'=4\mu'^2$, or $(0,0)$ when $T\perp R'$;
and $(C,C')$ for $(r,r')$, with $CC'=4\lambda^2$.

\begin{remark}[square-unit condition; cf.\ {\cite[eq.~(14)]{Mark2018}}]\label{lem:squareunit}
Comparing the three norm ratios shows $(A'BC)=(AB'C')$, so $w=AB'C'/(A'BC)$ is a totally
positive unit, and under \hSq{} $w=\eta^2$ for a unit $\eta>0$. Rescaling $r,t,r'$ by units
leaves $w$ unchanged, and changing the representatives of the factorisations multiplies it
by a unit square. Hence a configuration with given ideal factorisations exists if and only
if $(A'BC)=(AB'C')$ and the Gram matrix of Lemmas~\ref{lem:shortedge}--\ref{lem:closepair}
is admissible, and it is then unique up to unit multiples of its roots; one representative
per ideal factorisation counts each configuration once. When $T\perp R'$ there is no unit
condition.
\end{remark}

We name the five configuration types as follows, with Mark's equation numbers
\cite[Table~1]{Mark2018} in parentheses: SE$_1$ (15), short edge with $A'B'>0$; SE$_0$
(16), short edge with $T\perp R'$; SP$_1$ (22) and SP$_0$ (23), the same for short pairs;
CP (27), close pair. In each configuration we take $r,t,r'$ as the basis $e_1,e_2,e_3$ of
$K^3$. The next three lemmas are Mark's Lemmas~9--11 \cite{Mark2018}, with the unit
$\eta$ inserted; the proofs are Mark's.

\begin{lemma}[short edge]\label{lem:shortedge}
In the short-edge configuration, scaled so that $r^2=2A$, the Gram matrix of
$(r,t,r')$ is
\[
\begin{pmatrix}2A&-AB&-AC'\\-AB&2B&-A'B\eta\\-AC'&-A'B\eta&2A'Bw/B'\end{pmatrix},
\quad\text{or}\quad
\begin{pmatrix}2A&-AB&-AC'\\-AB&2B&0\\-AC'&0&2AC'/C\end{pmatrix}
\]
if $T\perp R'$.
\end{lemma}

\begin{lemma}[short pair]\label{lem:shortpair}
In a short pair, let $G$ be the Gram matrix of $(r,t,r')$; it has the same form as in
Lemma~\ref{lem:shortedge}, with $4<AB<36$. Let $q=G^{-1}e_3$. Then $s$ is a multiple of
$q$, and the root conditions of $s$ and of $r'$ with respect to each other hold if and only
if $\nu:=4/(r'^2\,(G^{-1})_{33})\in\Oo$ and $s=-\frac{2}{k\,(G^{-1})_{33}}\,q$ for a
divisor $k$ of $\nu$, taken up to units and with $k>0$ at $\mathrm{id}$.
\end{lemma}
The element $\nu$ is Mark's $N$ \cite[eq.~(21)]{Mark2018}, and $\nu/4$ is Allcock's
normalised norm $s_0^2$ \cite[Lemma~4]{Allcock2012Mem}:
\begin{equation}\label{eq:nu}
\nu=4+\frac{4\,(CC'+\beta+A'B')}{AB-4},\qquad
\beta=\sqrt{AB\,A'B'\,CC'}=\eta A'BC.
\end{equation}

\begin{lemma}[close pair]\label{lem:closepair}
In a close pair, with $G$ as in Lemma~\ref{lem:shortpair} (now also $4<A'B'<36$),
\[
s=-\frac{2}{k(G^{-1})_{33}}G^{-1}e_3,\qquad s'=-\frac{2}{k'(G^{-1})_{11}}G^{-1}e_1,
\]
where $k\mid\nu$ and $k'\mid\nu'$ with $\nu=4/(r'^2(G^{-1})_{33})$ and
$\nu'=4/(r^2(G^{-1})_{11})$ in $\Oo$, and $2(s\cdot s')/s^2$, $2(s\cdot s')/s'^2\in\Oo$.
\end{lemma}

\subsection{The ranges of the parameters}\label{sec:boxes}
The vertices $R\cap T$ (in a short edge) and $R'\cap T$ (in a short edge and a short
pair) are corners of a Coxeter polygon, so $AB,A'B'\in\{\gamma(m)\}$, except that
$A'B'=0$ when $T\perp R'$. For $1<\mu<3$, $4<AB<36$, and $CC'$ is described by the
following lemma.

\begin{lemma}[the parameter $CC'$]\label{lem:ccprime}
Let $P$ be the chamber of an admissible lattice.
\begin{enumerate}
\item If two walls $X,Y$ of $P$ are adjacent, meeting at angle $\pi/m$, then
  $4(\hat x\cdot\hat y)^2=\gamma(m)$. If they are not adjacent, then
  $4(\hat x\cdot\hat y)^2>4$.
\item $P$ has a configuration of Theorem~\ref{thm:thin} of one of the following kinds: a
  short edge with $CC'\in\{\gamma(m):m\ge3\}$ or $CC'>4$; a short pair or a close pair
  with $CC'>4$.
\end{enumerate}
\end{lemma}
\begin{proof}
(1) Non-adjacent walls of an acute-angled polygon do not meet \cite{Vinberg1985}, so
$\lvert\hat x\cdot\hat y\rvert\ge1$. Equality would make the span of $x,y$ degenerate,
containing an isotropic vector, which is impossible as $L$ is anisotropic.

(2) Take the configuration given by Theorem~\ref{thm:thin}. If $R$ and $R'$ are not
adjacent, $CC'>4$ by (1). They cannot be adjacent in a short pair or a close pair, which
would make $P$ a quadrilateral or a pentagon, against the edge counts of
Theorem~\ref{thm:thin}; in a short edge they are not orthogonal ($\lambda\ne0$), so if they
are adjacent at angle $\pi/m$ then $m\ge3$ and $CC'=\gamma(m)$.
\end{proof}
The enumeration therefore takes $CC'\in\{\gamma(m):m\ge3\}$ or $4<CC'<4\Kb^2$ for short
edges, and $4<CC'<4\Kb^2$ for short and close pairs. Every nonzero
$\zeta\in\{AB,A'B',CC'\}$ satisfies $0<\sigma(\zeta)<4$, because the conjugate form is
definite. Each range is therefore a finite box
$\{\zeta\in\Oo:\ \mathrm{lo}<\zeta<\mathrm{hi},\ 0<\sigma(\zeta)<4\}$, enumerated exactly.
A configuration is kept if its Gram matrix is admissible and $\lambda<\Kb$, decided
exactly.

\section{From configurations to candidate lattices}\label{sec:candidates}

Fix a configuration, with roots $x_1,\dots,x_k\in K^3$ ($k=3,4,5$) and Gram matrix $G$.
We list every SSF lattice $M$ in which all $x_i$ are roots.

\subsection{The reflective hull}
Let $\Lambda=\sum\Oo x_i$ be the root lattice, computed in Hermite normal form over $\Oo$
(using \hEuc), and let
\[
\hull=\{v\in K^3:\ 2(x_i\cdot v)/x_i^2\in\Oo\ \text{for all }i\},
\]
the dual of $\sum\Oo\,(2x_i/x_i^2)$, be the \emph{reflective hull}.

\begin{lemma}[completeness of the hull]\label{lem:hull}
If every $x_i$ is a root of a lattice $M$, then $\Lambda\subseteq M\subseteq\hull$.
Conversely, if $\Lambda\subseteq M\subseteq\hull$ and every $x_i$ is primitive in $M$, then
every $x_i$ is a root of $M$. So the lattices in which all $x_i$ are roots are exactly these
$M$, and the candidate stage is complete.
\end{lemma}
\begin{proof}
Roots lie in $M$, and the root condition of $x_i$, applied to every $v\in M$, says
$M\subseteq\hull$. Conversely, $M\subseteq\hull$ is the root condition of every $x_i$
on $M$, and primitivity is assumed.
\end{proof}
If $\Lambda\not\subseteq\hull$ (the $x_i$ are not mutually crystallographic), the
configuration has no lattices. The hull uses only the configuration roots, not all roots of
$\Lambda$ as in \cite[\S2.9]{Mark2018}: a root of $\Lambda$ need not remain a root of an
enlargement $M$, so a hull over all roots of $\Lambda$ would not give a completeness
statement.

\subsection{Local enumeration}
By \hEuc, the Smith normal form gives $\hull/\Lambda\cong\bigoplus_{j=1}^3\Oo/(a_j)$ with
$a_1\mid a_2\mid a_3$, together with bases adapted to it. The intermediate lattices
$\Lambda\subseteq M\subseteq\hull$ correspond to submodules of $\hull/\Lambda$, and these
decompose over the primes $\mathfrak p\mid a_3$ into $\mathfrak p$-primary parts. For each
$\mathfrak p$ the $\mathfrak p$-primary submodules are enumerated explicitly; the
enumeration is tested against Birkhoff's formula \cite{Birkhoff1935,Butler1994} for the
number of submodules (Appendix~\ref{sec:code}).

Let $c(M)$ be the content ideal of the Gram matrix of $M$. It can be a fractional ideal,
since $M\subseteq\hull$ need not be integral, and its canonical generator is defined as
in Section~\ref{sec:normalform}. Dividing $M$ by a generator of
$c(M)$ divides its determinant by the cube of that generator, so the primitive rescaling
of $M$ has squarefree determinant if and only if
\begin{equation}\label{eq:localssf}
v_{\mathfrak p}(\det M)-3\,v_{\mathfrak p}(c(M))\le1\qquad\text{for every prime }\mathfrak p .
\end{equation}
Both valuations at $\mathfrak p$ depend only on the localisation $M_{\mathfrak p}$, hence
only on the $\mathfrak p$-primary part of $M/\Lambda$. So local choices that fail
\eqref{eq:localssf} are discarded before the choices are combined across primes (by the
Chinese remainder theorem). Each combined $M$ is divided by the canonical generator $g$ of
$c(M)$; the lattice $M/g$ is primitive and admissible, and it is kept if its determinant is
squarefree and every $x_i$ is primitive in $M$. By Lemma~\ref{lem:hull}, the output is
exactly the set of SSF lattices, in the normal form of Section~\ref{sec:normalform}, in
which the configuration vectors are roots.

\subsection{Local simplicity}
This is Mark's local-simplicity condition \cite[\S2.8(3)]{Mark2018}: at each configuration
vertex of angle $\pi/m$ there must be exactly $m$ mirrors of $M$ through the vertex. The
step is sound, since a configuration given by Theorem~\ref{thm:thin} for the chamber of
$M$ consists of simple roots, and more mirrors would pass between the two configuration
edges. The mirrors through a vertex $v$ are counted by enumerating the positive definite
binary lattice $v^\perp\cap M$ and keeping the vectors that satisfy the root condition in
all of $M$. The roots of the binary lattice itself can be more numerous, and counting them
would discard genuine candidates.

\section{Deciding reflectivity}\label{sec:reflectivity}

Throughout, $L=(\Oo^3,G)$ is admissible, and $\mathbb H$, $O'(L)$ and the chambers are as
in Section~\ref{sec:reflgroups}. For $v$ timelike and $r$ a root we use the standard
formulas
\[
  \delta(r,v)=\frac{(r\cdot v)^2}{r^2\,\lvert v^2\rvert}
  =\sinh^2 \dist(v,r^\perp),
  \qquad
  \cosh^2 \dist(v,p)=\frac{(v\cdot p)^2}{v^2\,p^2} .
\]

\subsection{Exact enumeration of nearby mirrors}\label{sec:enum}
Fix timelike $v\in K^3$ and $\Delta\in\QQ_{>0}$. A root $r$ with
$\delta(r,v)\le\Delta$ satisfies, at the identity embedding,
\[
 r^2 + \frac{2(r\cdot v)^2}{\lvert v^2\rvert}\le(1+2\Delta)\,r^2,
\]
and the left side is a positive definite quadratic form in $r$ (a Minkowski majorant
of $G$ with respect to $v$). At $\sigma$ the form $G^\sigma$ is positive definite.

\begin{lemma}[finite enumeration]\label{lem:enum}
The set of roots with $\delta(r,v)\le\Delta$ is finite up to units (one representative per
mirror, with norm in the fixed window of Section~\ref{sec:reflgroups}), and it is computed
exactly.
\end{lemma}
\begin{proof}
Root norms are finitely many up to unit squares (Lemma~\ref{lem:rootnorm}): they are the
totally positive divisors of $2\det L$ modulo $U^2$, one class for each ideal divisor
(Section~\ref{sec:normalform}). Fix a norm $n$. Roots of norm $n$ lie in
$L_n=\Oo^3\cap\frac n2G^{-1}\Oo^3$ (the root condition). By \hQuad, restriction of scalars
identifies $L_n$ with a lattice in $\RR^6$ via $(\mathrm{id},\sigma)$, and
\[
Q(r)=\Bigl[r^2+\tfrac{2(r\cdot v)^2}{\lvert v^2\rvert}\Bigr]_{\mathrm{id}}
      +\bigl[r^2\bigr]_{\sigma}
\]
is a positive definite form on it with $Q(r)\le(1+2\Delta)n+\sigma(n)$ for every root
of norm $n$ in the set. So the set is finite up to units.

The vectors are listed exactly, by Fincke--Pohst \cite{FinckePohst1985} on a rational
positive definite form $Q^-\le Q$ with outward rounding (Appendix~\ref{sec:indep}), and every
listed vector is checked exactly: root condition, norm and $\delta(r,v)\le\Delta$.
\end{proof}
If a mirror $r^\perp$ meets the closed geodesic segment $[v,p]$, then, as
$\dist(v,r^\perp)\le\dist(v,p)$,
\begin{equation}\label{eq:segment}
\delta(r,v)\le \cosh^2 \dist(v,p)-1 .
\end{equation}

\subsection{Reflectivity certificates}
\begin{proposition}[polygon certificate]\label{prop:polygon}
Let $r_1,\dots,r_n$ ($n\ge3$, indices mod $n$) be roots such that
\begin{enumerate}
\item $r_i\cdot r_{i+1}\le 0$ and
  $\frac{4(r_i\cdot r_{i+1})^2}{r_i^2\,r_{i+1}^2}=\gamma(m_i)$
  with $m_i\ge2$; let $p_i$ span $r_i^\perp\cap r_{i+1}^\perp$;
\item after replacing $p_i$ by $-p_i$ if necessary, $p_i^2<0$,
  $r_l\cdot p_i<0$ for all $l\notin\{i,i+1\}$, and $p_1\cdot p_i<0$ for all $i$.
\end{enumerate}
Then $P=\{y\in\mathbb H: r_i\cdot y\le0\ \forall i\}$ is a compact Coxeter polygon whose
sides lie on mirrors of $L$, and $L$ is reflective.
\end{proposition}
\begin{proof}
By (2) the $p_i$ are timelike and lie in one sheet, and $P$ is the compact convex polygon
$\operatorname{conv}(p_1,\dots,p_n)$, with angles $\pi/m_i$ by (1). By Poincar\'e's polygon
theorem \cite{Beardon1983,Vinberg1985}, the reflections in its sides generate a discrete
group with fundamental domain $P$, a subgroup of finite covolume of $W(L)$; so $W(L)$ has
finite index in $O'(L)$.
\end{proof}

\begin{proposition}[chamber certificate]\label{prop:chamber}
Let $r_1,\dots,r_n$ satisfy (1) and (2) of Proposition~\ref{prop:polygon}, and suppose that
\begin{enumerate}
\setcounter{enumi}{2}
\item there are closed geodesic triangles $T_1,\dots,T_J$ with $\bigcup_j T_j\supseteq P$,
  timelike $c_j$ and $\Delta_j\in\QQ$ with $\cosh^2 \dist(c_j,t)-1\le\Delta_j$ for each
  corner $t$ of $T_j$, such that every root $r$ with $\delta(r,c_j)\le\Delta_j$ for some $j$
  satisfies $r\cdot p_i\le0$ for all $i$ or $r\cdot p_i\ge0$ for all $i$.
\end{enumerate}
Then $P$ is a chamber of $W(L)$.
\end{proposition}
\begin{proof}
Hyperbolic balls are convex, so $T_j\subseteq B_j=\{y:\sinh^2 \dist(c_j,y)\le\Delta_j\}$.
Suppose a mirror $r^\perp$ contains a point $y$ of $\operatorname{int}P$; then $y\in T_j$ for
some $j$, so $\delta(r,c_j)=\sinh^2 \dist(c_j,r^\perp)\le\sinh^2 \dist(c_j,y)\le\Delta_j$ and
(3) applies to $r$. But a line through an interior point of a compact polygon has vertices
strictly on both sides: a contradiction. So $\operatorname{int}P$ meets no mirror, while
each side lies on a mirror; hence $P$ is a chamber.
\end{proof}
So conditions (1) and (2) alone prove reflectivity. Condition (3), the enumeration of the
mirrors near $P$, is needed only to identify $P$ as \emph{the} chamber of $W(L)$; the side
counts of Theorems~\ref{thm:main} and~\ref{thm:main13} and the chamber invariant
(Lemma~\ref{lem:chamberinv}) use that. In practice the $T_j$
are obtained by subdividing the fan triangles $(v,p_i,p_{i+1})$, for a positive combination
$v$ of the $p_i$, and $c_j$ is a positive combination of the corners of $T_j$. The segment
condition of Lemma~\ref{lem:corner} below is checked in the same way, with geodesic
segments in place of triangles and~\eqref{eq:segment}.

\subsection{Non-reflectivity certificates}
\begin{lemma}[recognising a corner]\label{lem:corner}
Let $a,b$ be roots with $a\cdot b\le0$ meeting at angle $\pi/m$ at $v$, and suppose
exactly $m$ mirrors pass through $v$. Let $x$ be timelike with $a\cdot x<0$,
$b\cdot x<0$, $v$ in the sheet of $x$, $x$ on no mirror, and no mirror meeting the open
segment $(x,v)$. Then the chamber $P\ni x$ has $v$ as a vertex with walls
$a^\perp,b^\perp$, and near $v$ it is the sector $S=\{a\cdot y<0,\ b\cdot y<0\}$.
\end{lemma}
\begin{proof}
By the local structure of a chamber at a vertex \cite[Ch.~V, \S3.3]{Bourbaki},
\cite{Vinberg1971}, the stabiliser of $v$ in $W(L)$ is generated by the reflections it
contains; with exactly $m$ mirrors through $v$ it is dihedral of order $2m$, and these
mirrors cut a neighbourhood of $v$ into $2m$ sectors of angle $\pi/m$, one of which is $S$
(as $a\cdot b\le0$). The other mirrors avoid a neighbourhood of $v$, by local finiteness.
As $(x,v)$ meets no mirror and $x$ is on none, $(x,v)\subset P$, and its germ at $v$ lies
in $S$; hence $P$ agrees with $S$ near $v$.
\end{proof}

\begin{proposition}[translation certificate; {\cite{Vinberg1972}, \cite[\S4]{Mark2018}}]\label{prop:nonrefl}
Let $(x,a,b,c,d,g)$ satisfy: $(x,a,b)$ and $(x,c,d)$ satisfy the hypotheses of
Lemma~\ref{lem:corner} with the same $m$, at vertices $v$ and $v'$ in
$\mathcal C^+$; $g\in GL_3(\Oo)$, $g^{\mathsf T}Gg=G$; $ga=\theta c$ and $gb=\theta' d$ with
$\theta,\theta'>0$; $gv\cdot v'<0$; and $\mathrm{id}(\operatorname{tr} g)>3$. Then $L$ is not
reflective.
\end{proposition}
\begin{proof}
As $gv\cdot v'<0$ and $v'\in\mathcal C^+$, also $gv\in\mathcal C^+$, so $g$ preserves
$\mathcal C^+$ and lies in $O'(L)$; it permutes the mirrors and the chambers. It maps $v$
to a positive multiple of $v'$ (both span $c^\perp\cap d^\perp$), and the sector
$\{a\cdot y<0,b\cdot y<0\}$ onto $\{c\cdot y<0,d\cdot y<0\}$ (as $\theta,\theta'>0$). By
Lemma~\ref{lem:corner}, applied at both corners, $gP$ and $P$ agree near $v'$ with this
sector, so $gP=P$. If $g$ had finite order, its three eigenvalues would be roots of unity,
whether $\det g=1$ or $-1$, and $\lvert\operatorname{tr} g\rvert\le3$ at $\mathrm{id}$. So
$\operatorname{Stab}(P)$ is infinite and $L$ is not reflective.
\end{proof}

\subsection{Finding the certificates}\label{sec:walk}
The certificates are found by a heuristic search; each is checked on its own by
Propositions~\ref{prop:polygon} and~\ref{prop:chamber} or by Proposition~\ref{prop:nonrefl}.
A first search hops through the chamber, enumerating the mirrors near the current point.
Where it stalls, a \emph{boundary walk} in the spirit of Mark's walking \cite[\S4]{Mark2018}
follows the walls from corner to corner, and stops when the walk closes or when an isometry
maps an earlier corner, with its two walls, to the latest one.

\subsection{Isometry classes}\label{sec:classes}
The reflective candidates produced from different configurations are often isometric. They
are grouped into classes by explicit isometries, and different classes are separated by
the following invariant.

\begin{lemma}[chamber invariant]\label{lem:chamberinv}
For a reflective lattice $L$ with chamber $P$ and simple roots $r_1,\dots,r_n$ in cyclic
order, let $\iota(L)$ be the determinant ideal together with the cyclic sequence of
pairs (the ideal $(r_i^2)$, the angle between the sides $i$ and $i+1$), taken up to
dihedral symmetry. Then $\iota(L)$ does not depend on the choice of $P$, and isometric
lattices have the same $\iota$.
\end{lemma}
\begin{proof}
An isometry $\psi\colon L\to L'$, composed with
$-1$ if necessary, preserves the cones $\mathcal C^+$ and maps roots to roots and $P$ to a
chamber of $W(L')$, which some $w\in W(L')$ maps to a given chamber $P'$ by Vinberg's
theory. Then $w\psi$ maps the sides of $P$ to those of $P'$, preserving adjacency and
angles, and each primitive outward root to a unit multiple of one, while
$\det L=\det(\psi)^2\det L'$ with $\det\psi$ a unit.
\end{proof}

\begin{remark}[exact class counts]\label{rem:classes}
Suppose the reflective candidates over a field have been grouped into classes so that
(a) within each class every member is identified with the representative by an explicit
$g\in GL_3(\Oo)$ with $g^{\mathsf T}G_{\mathrm{rep}}g=G$, and (b) the representatives have
pairwise different invariants $\iota$. Then by Lemma~\ref{lem:chamberinv} the classes are
pairwise non-isometric, and no search is needed for this; so the number of classes is the
number of isometry classes of the reflective candidates, and also of similarity classes
(Section~\ref{sec:normalform}).
\end{remark}

\section{Corners of angle $\pi/4$ when $2$ is inert}\label{sec:b2}

Let $L$ be an admissible lattice, and let $r,s$ be simple roots at a corner of a chamber.
Write $\Lambda_{rs}=\Oo r+\Oo s$, let $z$ generate $\Lambda_{rs}^\perp\cap L$, and put
$M=\Lambda_{rs}\oplus\Oo z$. The glue group $L/M$ embeds in $\hull_{rs}/\Lambda_{rs}$,
where $\hull_{rs}$ is the reflective hull of $\{r,s\}$ (Section~\ref{sec:candidates})
inside $K\Lambda_{rs}$. The following extends Allcock's analysis of $B_2$ corners over $\ZZ$
\cite[Thm.~10 and Table~1]{Allcock2012Mem} to rings in which $2$ is inert.

\begin{proposition}[Allcock's $B_2$ analysis when $2$ is inert]\label{thm:B2}
Assume \hEuc{} and \hSq, and that $2$ is inert in $\Oo$. Let $L$ be an admissible SSF
lattice over $\Oo$ with a chamber corner of angle $\pi/4$, and let $d=-\det L$. Then
$L\cong\langle-d,1,1\rangle$.
\end{proposition}
\begin{proof}
As $2$ is inert, the norm ratio at
a $\pi/4$ corner is $2$ or $\frac12$ up to unit squares (Section~\ref{sec:angles}). So,
naming the roots suitably and rescaling them by units, $r^2=a$ and $s^2=2a$, with Gram
matrix $a\begin{psmallmatrix}1&-1\\-1&2\end{psmallmatrix}$ and $\det\Lambda_{rs}=a^2$. The
group $\hull_{rs}/\Lambda_{rs}\cong\Oo/2$ is generated by $s/2$, and since $2$ is inert it
has no submodules other than $0$ and itself. As $s$ is a root, it is primitive in $L$, so
$s/2\notin L$; hence $\Lambda_{rs}$ is saturated, $L\cap K\Lambda_{rs}=\Lambda_{rs}$, and
likewise $L\cap Kz=\Oo z$. So $L/M$ is the graph of an isomorphism between a subgroup of
$\hull_{rs}/\Lambda_{rs}$ and a subgroup of $(\Oo z)^\#/\Oo z$. A glue vector, normalised,
is $y=\alpha s/2+z/2$ with $\alpha\in(\Oo/2)^\times$, so $4y^2=2a\alpha^2+z^2$, and with glue
$\det L=a^2z^2/4$.
\begin{itemize}
\item If $2\nmid a$: integrality of $y^2$ forces $v_2(z^2)=1$ exactly, since $2$ is inert
  and $\alpha$ is a unit modulo $2$. Then $v_2(\det L)=-1$, which is impossible.
\item If $2\mid a$: then $4\mid2a\alpha^2$, so $4\mid z^2$ and $4\mid\det L$, and $L$ is
  not SSF.
\end{itemize}
So there is no glue, $L=\Lambda_{rs}\oplus\Oo z$, and $\det L=a^2z^2$. As $\det L$ is
squarefree, $a$ is a unit, and by \hSq{} it may be taken to be $1$. The lattice
$\begin{psmallmatrix}1&-1\\-1&2\end{psmallmatrix}$ has the orthonormal basis $r,\,r+s$.
Hence $L\cong\langle z^2,1,1\rangle$ with $z^2=\det L=-d$.
\end{proof}

\begin{remark}\label{rem:B2}
Over $\ZZ$, where $2$ is prime, Proposition~\ref{thm:B2} is read from Allcock's corner
symbols \cite[Table~1]{Allcock2012Mem}: at a $\pi/4$ corner there is either no glue ($X4Y$)
or the glue $(z+y)/2$ with $y$ the longer root ($X4^*Y$), which forces $4\mid\det L$.
Over $\ZZ[\sqrt2]$, where $2$ ramifies, the proof does not apply (Section~\ref{sec:zsqrt2}).
Conversely, $\langle-d,1,1\rangle$ always has a $\pi/4$ corner at $e_1$: this is the
standard $B_n$ starting configuration of Vinberg's algorithm \cite{Vinberg1972}.
\end{remark}

\begin{corollary}\label{cor:B2-fields}
Over $\ZZ[\varphi]$ and over $\ZZ[\omega]$, every admissible SSF lattice with a chamber
corner of angle $\pi/4$ is isometric to $\langle-d,1,1\rangle$, where $d=-\det L$.
\end{corollary}
\begin{proof}
\hEuc{} and \hSq{} hold, and $2$ is inert, by Propositions~\ref{prop:zphi}
and~\ref{prop:zsqrt13}.
\end{proof}

\part{Three fields with a unit of norm $-1$}\label{part:special}
\section{Results over $\ZZ[\sqrt2]$: validation}\label{sec:zsqrt2}

Before trusting the method over $\ZZ[\varphi]$ and $\ZZ[\omega]$, we ran it, unchanged except
for the field profile $(c_0,c_1)=(2,0)$, $\varepsilon=1+\sqrt2$, over $\ZZ[\sqrt2]$ and
compared it with Mark~\cite{Mark2018}. The ring $\ZZ[\sqrt2]$ satisfies \hEuc, \hQuad{} and
\hNeg, with $N(1+\sqrt2)=-1$. Here $2=(\sqrt2)^2$ ramifies, $3$ is inert, and the admissible
angles are $\pi/m$ for $m\in\{2,3,4,6,8\}$.

The counts of Section~\ref{sec:configurations} are exactly
Mark's Table~1:
\begin{center}
\begin{tabular}{lccccc}
\toprule
type & SE$_1$ (15) & SE$_0$ (16) & SP$_1$ (22) & SP$_0$ (23) & CP (27)\\
\midrule
configurations & 282 & 1736 & 5777 & 88836 & 97526\\
\bottomrule
\end{tabular}
\end{center}
They are obtained with the restriction of Section~\ref{sec:boxes} to the values
$\gamma(m)$. Mark's Lemma~9 is printed with the larger range $0<AB<4$, which is also valid
(it only adds values that are not angles of a Coxeter polygon) but gives $360$
configurations of type SE$_1$ and $1794$ of type SE$_0$, which do not match Table~1. For
type CP the configurations also agree one by one with Mark's matrix
\cite[eq.~(27)]{Mark2018}.

\paragraph{Candidates and reflectivity.} Our candidate stage
(Section~\ref{sec:candidates}) is complete by Lemma~\ref{lem:hull}. Its counts are not
comparable item by item with the ``enlargements'' columns of \cite[Table~1]{Mark2018},
which use a hull over all roots of the root lattice and, by Mark's own account, contain
redundancies. After the local-simplicity filter there are $2373$ candidates, all decided by
certificates: $1280$ reflective and $1093$ non-reflective. The hop search
(Section~\ref{sec:walk}) decided $2195$ of them, and the boundary walk the last $178$, all
non-reflective.

The appendix of \cite{Mark2018} lists $522$ Gram matrices with their simple roots. For $261$
entries the printed roots are all the walls of the chamber; for the other $261$ the chamber
has a symmetry of order~$2$ and only half of its walls are printed (Mark's notation
$(\dots)2$). Every entry passes our polygon and chamber certificates, with the printed
roots as walls, respectively as half of them. The $522$ entries fall into $144$ isometry
classes, by explicit isometries. Mark's abstract and Theorem~1 state that there are $432$
SSF reflective forms. Numerically $432=3\cdot144$, but the list is not a uniform triple
count: by number of sides, Mark's entries and our classes of them are $3$ and $3$
(triangles), $35$ and $14$ (quadrilaterals), $49$ and $9$ (pentagons), $115$ and $25$
(hexagons), and so on. We could not reconcile $432$ with the printed list, and use the
number backed by certificates.

\paragraph{Two new classes.} Our reflective candidates form $146$ classes. These include
every one of Mark's $144$, each matched by an explicit isometry, together with $2$ classes
that occur in none of Mark's entries:
\begin{itemize}
\item a quadrilateral with angles $\pi/8,\pi/2,\pi/8,\pi/2$ and $\det=4-5\sqrt2$;
\item a hexagon with angles $\pi/4,\pi/2,\pi/8,\pi/4,\pi/2,\pi/8$ and
  $\det=-9-7\sqrt2$.
\end{itemize}
Each is separated from every entry of Mark's list by the chamber invariant
(Lemma~\ref{lem:chamberinv}). Their Gram matrices and simple roots are in
Appendix~\ref{sec:zsqrt2-new}. Both certificates hold, and are confirmed by a second run of
our own Vinberg implementation and by the independent re-check (Section~\ref{sec:indep}).
The hexagon is isometric to $\langle-(9+7\sqrt2),1,1\rangle$, and AlVin~\cite{AlVinRepo}, run
on the equivalent form $\langle-(-1+3\sqrt2),1,1\rangle$ (the two values of $d$ differ by
the unit square $(1+\sqrt2)^2$), terminates with exactly our six walls. AlVin accepts only
diagonal forms, and the quadrilateral, which has no $\pi/4$ corner, is not diagonal.

Both classes arise from short-edge configurations, whose counts agree with Mark's. Mark
enlarges the root lattice $\Lambda$ of a configuration inside the hull
$H=\{v:2(r\cdot v)/r^2\in\Oo\text{ for every root }r\text{ of }\Lambda\}$
\cite[\S2.9]{Mark2018}. As $2r/r^2\in\Lambda^\#\cap\frac2{r^2}\Lambda$ for each root $r$,
$H$ contains $\bigcap_n\bigl(\Lambda+\frac n2\Lambda^\#\bigr)$, $n$ running over the root
norms of $\Lambda$; we checked exactly that each new lattice lies in this intersection for
at least one of its configurations. So both lie in Mark's hull, and were lost at a later
step of her computation, which we cannot identify from the paper.

\paragraph{Twins.} Each new class is a \emph{twin} of one of Mark's entries: same angles and
same $\lvert N(\det)\rvert$ ($34$, resp.\ $17$), with the determinant over the other prime
above $17$. Twins are common: among our $146$ classes there are $34$ twin pairs, and Mark's
list contains both members of $32$ of them and one member of the other two, whose missing
members are our new classes. There are $29$ twin pairs over $\ZZ[\varphi]$ and $3$ over
$\ZZ[\omega]$. We know of no operation on lattices that turns a class into its twin, so
this is an observation on the data.

The $146$ classes have pairwise different chamber invariants, so both counts, $144$ for
Mark's entries and $146$ for ours, are exact (Remark~\ref{rem:classes}). That $144$ is also
our count over $\ZZ[\varphi]$ is a coincidence: the chamber shapes differ.

\paragraph{The $\pi/4$ corners.} Over $\ZZ[\sqrt2]$, $2$ ramifies and
Proposition~\ref{thm:B2} does not apply. Still, each of the $27$ classes with a $\pi/4$
corner is isometric to some $\langle-d,1,1\rangle$, by an explicit isometry; this is an
observation on the data. The $146$ classes, with their determinants, simple roots, members
and the isometries to Mark's entries, are in the code repository
(Appendix~\ref{sec:code}); only the two new classes are printed here
(Appendix~\ref{sec:zsqrt2-new}).

\section{Arithmetic of $\ZZ[\varphi]$}\label{sec:zphi-arithmetic}

Let $\Oo=\ZZ[\varphi]$, $\varphi^2=1+\varphi$, $K=\QQ(\sqrt5)$, with
$\mathrm{id}(\varphi)=\frac{1+\sqrt5}2$ and $\sigma(\varphi)=\frac{1-\sqrt5}2$. The field
profile is $(c_0,c_1)=(1,1)$, $\varepsilon=\varphi$, and the unit group is
$\pm\varphi^{\ZZ}$. Put $\pp=3-\varphi$ and $\rho=\gamma(10)=2+\varphi$. The embeddings
send $x+y\varphi$ to $\frac12\bigl((2x+y)\pm y\sqrt5\bigr)$, so the sign of an element at
either embedding is decided by integer arithmetic.

\begin{proposition}\label{prop:zphi}
\begin{enumerate}
\item \hEuc{} and \hQuad{} hold: $\Oo$ is norm-Euclidean, hence a PID, and $[K:\QQ]=2$.
\item $N(\varphi)=-1$, so $\varphi$ is a unit and \hNeg, hence \hSq, hold.
\item $5=\varphi^2\pp^2$ and $N(\pp)=5$: $5$ ramifies, and $\Oo/\pp\cong\mathbb F_5$.
\item $2$ and $3$ are inert: $\Oo/2\cong\mathbb F_4$ and $\Oo/3\cong\mathbb F_9$.
\item $\gamma(m)\in\Oo$ exactly for $m\in\{2,3,4,5,6,10\}$, with
  $\gamma=0,1,2,\varphi^2,3,\rho$, where $\rho=\varphi\sqrt5=\varphi^2\pp$ is an
  associate of $\pp$ (note $\sqrt5=2\varphi-1=\varphi\pp$).
\end{enumerate}
\end{proposition}
\begin{proof}
(1) is \cite[\S14.7]{HardyWright} (Remark~\ref{rem:rounding}).
(2) and (3) are direct computations. (4) is the standard splitting of $2$ and $3$ in
$\QQ(\sqrt5)$. (5) By Lemma~\ref{lem:gamma}, only $m\in\{2,3,4,5,6,8,10,12\}$ can occur;
$\gamma(8)=2+\sqrt2$ and $\gamma(12)=2+\sqrt3$ are not in $K$, and the listed values are
direct computations.
\end{proof}

\paragraph{Norm ratios at corners.} By Corollary~\ref{cor:ratio}, the table of norm ratios
is as follows.
\begin{center}
\begin{tabular}{cccc}
\toprule
$m$ & $\gamma(m)$ & factorisation & $r^2/s^2$ up to unit squares\\
\midrule
3 & 1 & unit & 1\\
4 & 2 & inert prime & 2\\
5 & $\varphi^2$ & unit & 1\\
6 & 3 & inert prime & 3\\
10 & $\rho$ & $\pp\cdot$unit & $\rho$\\
\bottomrule
\end{tabular}
\end{center}

\section{Results over $\ZZ[\varphi]$}\label{sec:zphi-results}

\begin{theorem}[computer-assisted]\label{thm:main}
Up to similarity, there are exactly $144$ strongly squarefree reflective hyperbolic lattices
of rank~$3$ over $\ZZ[\varphi]$, hyperbolic at the fixed place $\mathrm{id}$
(Section~\ref{sec:lattices}); equivalently, there are $144$ isometry classes of primitive admissible
ones (Remark~\ref{rem:classes}). Their numbers of sides are:
\begin{center}
\begin{tabular}{l*{15}{c}}
\toprule
sides & 3 & 4 & 5 & 6 & 7 & 8 & 9 & 10 & 11 & 12 & 13 & 14 & 16 & 18 & 24\\
classes & 4 & 19 & 15 & 24 & 6 & 24 & 2 & 16 & 1 & 14 & 1 & 7 & 4 & 6 & 1\\
\bottomrule
\end{tabular}
\end{center}
The proof rests on the computation below; Table~\ref{tab:status} gives the status of each
of its parts.
\end{theorem}

\begin{table}[ht]
\centering\small
\caption{What Theorem~\ref{thm:main} rests on.}\label{tab:status}
\begin{tabular}{>{\raggedright\arraybackslash}p{7.4cm}>{\raggedright\arraybackslash}p{4.4cm}}
\toprule
component & status\\
\midrule
reflectivity of the $144$ class representatives, given \leanref{VinbergChamber} & checked by the Lean kernel (Appendix~\ref{sec:lean-certs})\\
the $996$ isometries between the $1140$ reflective candidates and the representatives & checked by the Lean kernel\\
completeness of the configurations (Theorem~\ref{thm:thin}, Section~\ref{sec:configurations}) and of the candidates (Section~\ref{sec:candidates}); the local-simplicity filter & proved in the text; computed exactly by the implementation\\
the $1290$ translation certificates of non-reflectivity (Proposition~\ref{prop:nonrefl}) & checked exactly by the implementation\\
pairwise non-isometry of the classes (Lemma~\ref{lem:chamberinv} and Remark~\ref{rem:classes}) & checked exactly by the implementation\\
Allcock's thin-part theorem; Vinberg's theory & imported (Appendix~\ref{sec:imported})\\
\bottomrule
\end{tabular}
\end{table}

In outline, the computation is as follows.
\begin{itemize}
\item \emph{Configurations} (Section~\ref{sec:configurations}): there are $298$, $1636$,
  $2946$, $36961$ and $23700$ of types SE$_1$, SE$_0$, SP$_1$, SP$_0$ and CP. For CP, every
  configuration passing the root conditions of Lemma~\ref{lem:closepair} also agrees
  with the form of \cite[eq.~(27)]{Mark2018}.
\item \emph{Candidates} (Section~\ref{sec:candidates}): the SSF, locally simple
  enlargements number $117$, $373$, $204$, $1172$ and $564$, so $2430$ in all.
\item \emph{Reflectivity} (Section~\ref{sec:reflectivity}): every candidate is decided
  by a certificate, re-verified with the final checkers. There are $1140$ reflective
  candidates (polygon and chamber certificates) and $1290$ non-reflective ones
  (translation certificates); none is undetermined.
\item \emph{Classes}: the $1140$ reflective candidates fall into $144$ classes, each
  identification given by an explicit $g\in GL_3(\ZZ[\varphi])$, and the $144$
  representatives have pairwise different chamber invariants. By
  Remark~\ref{rem:classes}, $144$ is exact.
\end{itemize}

The following known reflective lattices all occur, each
with a certified chamber and an explicit isometry to one of our classes (numbers \# refer
to the list in Appendix~\ref{sec:fulllist}):
\begin{itemize}
\item $\langle-\varphi,1,1\rangle$ (\#2), Bugaenko \cite{Bugaenko1984}: triangle with angles
  $(\frac\pi4,\frac\pi2,\frac\pi5)$;
\item $\langle-\sqrt5,1,1\rangle$ (\#1), listed in \cite[\S6.8.3.2]{Guglielmetti2017} as
  $\langle-1-3\Theta_5,1,\dots,1\rangle$ with $\Theta_5=\varphi$; since
  $1+3\varphi=\varphi^2\sqrt5$, it is the same lattice up to a unit square in $d$. It is a
  triangle $(\frac\pi4,\frac\pi2,\frac\pi{10})$;
\item $\langle-(3+2\sqrt5),1,1\rangle$ (\#10) and $\langle-(-3+2\sqrt5),1,1\rangle$ (\#9),
  from the author's thesis \cite[\S3.2]{McLeod2013}: quadrilaterals
  $(\frac\pi4,\frac\pi2,\frac\pi2,\frac\pi3)$. The chambers given there miss one wall, of
  norm associate to $d$, resp.\ $2d$, as also found in \cite[\S6.8.3.3]{Guglielmetti2017};
\item $\langle-\varphi,2+\varphi,1\rangle$ (\#6) \cite[\S6.8.3]{Guglielmetti2017}:
  quadrilateral $(\frac\pi2,\frac\pi2,\frac\pi3,\frac\pi2)$.
\end{itemize}
The isometries $g\in GL_3(\Oo)$, with $g^{\mathsf T}G_{\#}g$ equal to the diagonal form,
are recorded with the data (Appendix~\ref{sec:code}).

The \emph{Vinberg field} of a Coxeter polygon is the
field generated by the cyclic products $g_{i_1i_2}g_{i_2i_3}\cdots g_{i_ki_1}$ of the entries
of its Gram matrix $(g_{ij})$ \cite{Vinberg1967}. Exactly twelve compact Coxeter triangles
are arithmetic with Vinberg field $\QQ(\sqrt5)$ \cite{Takeuchi1977}. All twelve are realised
by SSF lattices. In every such lattice the three triangle roots are roots, so the triangle
group is a subgroup of $W(L)$. Four of the triangles are chambers: $(2,3,10)$, $(2,4,5)$,
$(2,4,10)$ and $(2,5,6)$. In the other eight, $W(L)$ is strictly larger, with certified
chamber:
\begin{center}
\begin{tabular}{ll}
\toprule
chamber of $W(L)$ & triangles contained in it\\
\midrule
$(2,3,10)$ & $(3,3,5)$, $(5,5,5)$, $(2,5,10)$\\
$(2,4,5)$ & $(2,5,5)$\\
$(2,4,10)$ & $(2,10,10)$, $(4,4,5)$, $(5,10,10)$\\
$(2,5,6)$ & $(3,5,5)$\\
\bottomrule
\end{tabular}
\end{center}
Each containment is one of Singerman's inclusions of triangle groups
\cite{Singerman1972}. The resulting grouping agrees with Takeuchi's commensurability
classes \cite{Takeuchi1977b}, in the table reproduced in \cite[Table App~1]{NaganoShiga2016}:
the triangles in the chambers $(2,4,5)$ and $(2,4,10)$ form Takeuchi's class VI, those in
$(2,5,6)$ class VII, and those in $(2,3,10)$ class VIII.

\paragraph{The diagonal family.} By Corollary~\ref{cor:B2-fields}, a lattice with a $\pi/4$
corner is $\langle-d,1,1\rangle$. This holds on the data: $38$ of the $144$ classes have a
$\pi/4$ corner, and each is isometric to $\langle-d,1,1\rangle$ with $d=-\det L$ by an
explicit isometry. We ran all $149$ classes of $d$, up to unit squares, with $\langle-d,1,1\rangle$ SSF
admissible and $|N(d)|\le400$. Exactly $38$ are reflective, and they are the $38$ classes above; the other
$111$ have non-reflectivity certificates. The largest $|N(d)|$ among the reflective ones is
$341$.

As a cross-check we ran AlVin \cite{Guglielmetti2017,AlVinRepo} on all $149$ forms. AlVin
accepts only diagonal forms, so this check covers the diagonal family and not the other
classes; those are covered by the independent re-check of Appendix~\ref{sec:indep}. AlVin
never contradicts our results. It does not terminate for the $111$ non-reflective forms,
and within a time limit of $600$ s per form it terminates for $32$ of the $38$ reflective
ones, each time with our simple roots up to units; for the other six, every root it prints
is a root of our chamber. The runs are described in the code repository
(Appendix~\ref{sec:code}).

\section{Results over $\ZZ[\omega]$, $\omega=\frac{1+\sqrt{13}}2$}\label{sec:zsqrt13}

Let $\Oo=\ZZ[\omega]$ with $\omega^2=3+\omega$, $K=\QQ(\sqrt{13})$,
$\mathrm{id}(\omega)=\frac{1+\sqrt{13}}2$ and $\sigma(\omega)=\frac{1-\sqrt{13}}2$. The field
profile is $(c_0,c_1)=(3,1)$, and $\varepsilon=1+\omega$.

\begin{proposition}\label{prop:zsqrt13}
\begin{enumerate}
\item \hEuc{} and \hQuad{} hold: $\Oo$ is norm-Euclidean, hence a PID, and $[K:\QQ]=2$.
\item $N(\varepsilon)=-1$, so \hNeg, hence \hSq, hold.
\item $2$ is inert, so $\Oo/2\cong\mathbb F_4$. $3=-\omega\,\sigma(\omega)$ splits, with
  $N(\omega)=-3$. $13=(2\omega-1)^2$ ramifies.
\item $\gamma(m)\in\Oo$ exactly for $m\in\{2,3,4,6\}$, with $\gamma=0,1,2,3$.
\end{enumerate}
\end{proposition}
\begin{proof}
(1) is \cite[\S14.7]{HardyWright} (Remark~\ref{rem:rounding}).
(2) $N(1+\omega)=1+1-3=-1$.
(3) The splitting of $2$, $3$ and $13$ in $\QQ(\sqrt{13})$ is standard, and the identities
are direct computations.
(4) By Lemma~\ref{lem:gamma}, since $\gamma(5),\gamma(10)$ generate $\QQ(\sqrt5)$ and
$\gamma(8),\gamma(12)$ generate $\QQ(\sqrt2)$ and $\QQ(\sqrt3)$, none of which is $K$.
\end{proof}
The new feature compared with $\ZZ[\varphi]$ is that $3$ splits. Since $2$ is inert,
Corollary~\ref{cor:B2-fields} applies.

\subsection{Results}

\begin{theorem}[computer-assisted]\label{thm:main13}
The lattice stage produces $811$ locally simple SSF candidates over $\ZZ[\omega]$
(hyperbolic at the fixed place $\mathrm{id}$, Section~\ref{sec:lattices}):
\begin{itemize}
\item $26$ of type SE$_1$, $112$ of type SE$_0$, $55$ of type SP$_1$, $433$ of type SP$_0$
  and $185$ of type CP;
\item from $78$, $743$, $1792$, $37671$ and $20071$ configurations respectively.
\end{itemize}
Of the $811$ candidates, $365$ are certified reflective and $446$ are certified
non-reflective. The reflective ones form exactly $39$ isometry classes, distinguished by
their chamber invariants (Lemma~\ref{lem:chamberinv}). So there are exactly $39$
similarity classes of SSF reflective lattices of rank~$3$ over $\ZZ[\omega]$. The number of the $39$ classes with $k$ sides is:
\begin{center}
\begin{tabular}{l|ccccccccccc}
sides & 4&5&6&7&8&9&10&12&14&16&18\\ \hline
classes & 8&2&6&1&7&1&4&4&4&1&1
\end{tabular}
\end{center}
\end{theorem}
\paragraph{What the result rests on.} The parts of the proof have the status of
Table~\ref{tab:status}, with one difference: none of the reflectivity certificates or
isometries over $\ZZ[\omega]$ has been checked by the Lean kernel, so they are checked
exactly by the implementation only. Of the formal development, the arithmetic of the
ring (items (1)--(3) of Proposition~\ref{prop:zsqrt13}) and the general lemmas that are
stated for every order $\ZZ[\theta]$ with a principal ideal ring instance apply here; in
particular Lemma~\ref{lem:rootnorm} is checked also over $\ZZ[\omega]$
(\leanref{root\_norm\_dvd}, with the instance \leanref{zsqrt13\_isPID}).

The $39$ classes are listed in Appendix~\ref{sec:list13}. Two candidates, with
determinants of norms $-26924$ and $-181068$, have very long chamber sides, and their
translation certificates, with $\operatorname{tr}g$ of order $10^{54}$ and $10^{57}$, take a
few minutes to check; both are non-reflective.

\begin{proposition}\label{prop:notriangle13}
No admissible lattice $L$ over $\ZZ[\omega]$ (SSF or not) is reflective with a triangular
chamber.
\end{proposition}
\begin{proof}
Let $L$ be reflective, with a triangle as its chamber. By Proposition~\ref{prop:zsqrt13}(4),
the angles of the triangle are $\pi/m$ with $m\in\{2,3,4,6\}$, so the entries
$-\cos(\pi/m)$ of its normalised Gram matrix lie in $\{0,-\frac12,-\frac{\sqrt2}2,
-\frac{\sqrt3}2\}$. Every cyclic product of these entries is a product of factors
$\cos^2(\pi/m)\in\QQ$ and of the product of the three entries, which lies in
$\QQ\cdot\{1,\sqrt2,\sqrt3,\sqrt6\}$. So the Vinberg field of the triangle is $\QQ$,
$\QQ(\sqrt2)$, $\QQ(\sqrt3)$ or $\QQ(\sqrt6)$. The group $W(L)$ has finite index in
$O'(L)$, so it is arithmetic with ground field $K=\QQ(\sqrt{13})$. Its ground field is $K$
and not $\QQ$, because the form is hyperbolic at $\mathrm{id}$ and definite at $\sigma$. By
Vinberg's criterion \cite{Vinberg1967}, the ground field of an arithmetic reflection group
is the Vinberg field of its fundamental polygon, a contradiction.
\end{proof}
The computation agrees: the triangle's short edge is a configuration with $CC'=\gamma(m)$
(Lemma~\ref{lem:ccprime}), so for an SSF lattice some candidate would have a triangular
chamber, and none of the $39$ classes has three sides.

Thirteen of the $39$ classes have a $\pi/4$ corner. Each is
isometric to some $\langle-d,1,1\rangle$, by an explicit isometry, as
Corollary~\ref{cor:B2-fields} predicts. Conversely, among the $198$ classes of $d$ with
$|N(d)|\le400$, exactly $13$ forms $\langle-d,1,1\rangle$ are reflective: these are the same
thirteen lattices. The other $185$ are certified non-reflective. Two of the thirteen are
known to be reflective: $\langle-(-2+\omega),1,1\rangle\cong\langle-\varepsilon,1,1\rangle$,
which is unimodular \cite[Thm.~6.2]{BogachevTG2023}, and
$\langle-(-6+3\omega),1,1\rangle\cong\langle-(3+3\omega),1,1\rangle$, listed in
\cite[\S6.8.3.2]{Guglielmetti2017} as $\langle-3-3\Theta_{13},1,\dots,1\rangle$ with
$\Theta_{13}=\omega$. The identities $-2+\omega=\varepsilon^{-1}$ and
$3+3\omega=\varepsilon^2(-6+3\omega)$ show that the forms of the sources are ours up to a
unit square in $d$.

\paragraph{Cross-check with AlVin.} For all $198$ diagonal forms we ran
AlVin~\cite{Guglielmetti2017,AlVinRepo} over $\QQ(\sqrt{13})$, with a wall-clock limit of
$30$ minutes ($1800$ s) per form and eight runs in parallel:
\begin{itemize}
\item in $195$ cases it agrees exactly with our chambers or our non-reflectivity
  certificates;
\item in $2$ cases it did not finish within the time limit, and every root it printed is
  a root of our chamber;
\item for $\langle-\omega,1,1\rangle$ it terminates with a pentagon, whereas our
  chamber is a quadrilateral with angles $\pi/4,\pi/2,\pi/3,\pi/2$.
\end{itemize}
In the last case the vector $r=(\omega-1,\omega,0)$ has $r^2=6-2\omega\gg0$ and
$2(e_j\cdot r)/r^2\in\{-2-\omega,1+\omega,0\}\subset\Oo$, so $r$ is a root. Its mirror
meets the interior of AlVin's pentagon, so the pentagon is not a chamber. Its area,
$5\pi/4$, is three times that of our quadrilateral.
The norm of $r$ is $6-2\omega=2\omega(\omega-2)$, that is $2d$ times the unit $\omega-2$ of norm
$-1$, where $d=\omega$ is not totally positive: the same kind of root as the walls of
\#9 and \#10 over $\ZZ[\varphi]$ that the author's thesis \cite{McLeod2013} misses (Section~\ref{sec:zphi-results}),
as also found in \cite[\S6.8.3.3]{Guglielmetti2017}.

\section{Open problems}\label{sec:limitations}

\begin{enumerate}
\item The other real quadratic fields with \hEuc{} and \hNeg{} are $\QQ(\sqrt D)$ for
  $D\in\{17,29,37,41,73\}$ \cite{ChatlandDavenport1950}. For them division by rounding is
  not Euclidean (Appendix~\ref{sec:code}), so they need another implementation of the
  division, or Hermite and Smith forms computed from principal generators, which would
  also allow class number one in place of \hEuc. The fields with $2$ inert, $D=29$ and
  $37$, are the natural next cases, since Proposition~\ref{thm:B2} and
  Lemma~\ref{lem:rootglue} apply to them.
\item Allcock classifies all reflective lattices of rank~$3$ over $\ZZ$, not only the SSF
  ones, by reducing a non-SSF lattice to one of smaller $\lvert\det\rvert$ by $p$-filling
  or rescaled $p$-duality \cite{Allcock2012Mem}. In our method the SSF hypothesis enters
  only in the candidate stage, in Lemma~\ref{lem:rootglue} and in
  Proposition~\ref{thm:B2}; we have not checked that Allcock's reduction carries over to a
  principal ideal domain.
\item We do not determine which of the $144$ reflection groups over $\ZZ[\varphi]$ are
  maximal, or their commensurability classes, beyond the triangle groups of
  Section~\ref{sec:zphi-results}.
\item Allcock's alternative to Vinberg's algorithm \cite{Allcock2021} is close in spirit to
  our boundary walk (Section~\ref{sec:walk}); we have not compared the two. Effective
  bounds for Vinberg's algorithm \cite{BelolipetskyKapovich2024} might turn time limits in
  higher-dimensional searches into proofs.
\end{enumerate}

\appendix
\section{Imported results, formal verification and the class lists}\label{sec:appendix}

\subsection{Results used without formal proof}\label{sec:imported}
The text uses Allcock's thin-part theorem (Theorem~\ref{thm:thin}), Vinberg's theory
(Section~\ref{sec:reflgroups}) and Takeuchi's list of arithmetic triangles
\cite{Takeuchi1977} without formal proof. The formal development states one imported
result, \leanref{VinbergChamber}, as a named proposition (\texttt{def \dots : Prop}) with
its source: for an admissible lattice over an order $\ZZ[\theta]$ whose discriminant is
not a square, $W(L)$ acts simply transitively on the chambers in either sheet, and $L$ is
reflective if and only if some chamber is compact \cite{Vinberg1972}. It is not an axiom:
a theorem that uses it takes it as an explicit hypothesis \texttt{(hV : VinbergChamber)},
and \texttt{\#print axioms} reports only \texttt{propext}, \texttt{Classical.choice} and
\texttt{Quot.sound}.

\subsection{Formal verification}\label{sec:lean-certs}
The formal results are proved in Lean~4 with Mathlib and checked by the kernel without
additional axioms. Over $\ZZ[\varphi]$, the reflectivity of every
class and the isometries within classes are checked by the kernel; over $\ZZ[\sqrt2]$ and
$\ZZ[\omega]$ no certificates are formalised: the ring arithmetic is, and over $\ZZ[\omega]$
also the general lemmas stated for any $\ZZ[\theta]$ that is a principal ideal ring, such as
Lemma~\ref{lem:rootnorm}.

For each class of Theorem~\ref{thm:main}, a Lean module states
\[
\texttt{theorem reflective (hV : VinbergChamber) : Reflective hd.le G}
\]
for the Gram matrix $G$ of the class, given as a literal. Here \leanref{Reflective}
means that $W(L)$, generated by the reflections in the roots, has finite index in $O(L)$,
equivalently in $O'(L)$. The proof is a soundness theorem applied to Boolean checks that
the kernel evaluates by \texttt{decide +kernel}; nothing is evaluated outside the kernel
(no \texttt{native\_decide}), and there is no \texttt{sorry}. The program that writes the
certificates is therefore not trusted. The Lean toolchain and Mathlib are v4.35.0 (Mathlib
commit \texttt{56a005855ea17e0b0958f73ec801ae140b0a1679}); the trusted base is as in
Table~\ref{tab:status}.

The certificate proves the conclusion of Propositions~\ref{prop:polygon}
and~\ref{prop:chamber}, with a different bound on the mirrors near the polygon: instead of
the balls and $\Delta_j$ of condition~(3), a chain of cells covering the polygon, each with
a centre and a crossing bound on $\cosh^2\dist$ at the ends of its segments (the lemmas
\leanref{segment\_lat} and \leanref{hone\_of\_cells}). It
consists of: the simple roots, the vertices, their incidences and signs, and a
$G$-orthogonal basis that witnesses the signature at $\mathrm{id}$ and definiteness at
$\sigma$; the \emph{bridge}, proved in the cone model over $\RR$, that a polygon on whose
vertices every root takes one sign is a compact chamber; the bound $r^2\mid2\det G$ and an
explicit window of root norms, computed by the kernel, that is a fundamental domain for unit
squares; and, for a cover of the polygon by cells, a crossing bound and a Fincke--Pohst
enumeration over $\ZZ^6$ (restriction of scalars) of the roots of each window norm that
could cross the polygon, each checked to take one sign on the vertices.
\leanref{VinbergChamber} enters only through the bridge, which turns a compact chamber into
\leanref{Reflective}.

All $144$ class certificates over $\ZZ[\varphi]$ are checked by the kernel, and so are
all $996$ isometries identifying the $1140$ reflective candidates with the $144$ class
representatives. The other formalised results (the ring arithmetic of
Propositions~\ref{prop:zphi} and~\ref{prop:zsqrt13}, Lemma~\ref{lem:rootnorm}, and the
certificate checkers) are listed, with their Lean names, in the code repository
(Appendix~\ref{sec:code}).

\subsection{Independent re-check of the certificates}\label{sec:indep}
Every certificate was checked a second time by a separate program, written in PARI/GP
\cite{PARI2} for this purpose. It shares no code with the search or with the first checkers.
Its input is a transcription of the certificate data into PARI syntax, made by a short
script that does no arithmetic. Elements of $\Oo$ are PARI quadratic numbers, and every
sign is decided exactly. The program checks:
\begin{itemize}
\item for every reflective candidate, the polygon certificate
  (Proposition~\ref{prop:polygon}), and for every class representative, the chamber
  certificate (Proposition~\ref{prop:chamber});
\item for every non-reflective candidate, the translation certificate
  (Proposition~\ref{prop:nonrefl}), including the two mirror conditions of
  Lemma~\ref{lem:corner}, which it decides by its own enumeration of roots;
\item every isometry between members of a class;
\item that the class representatives have pairwise distinct chamber invariants
  (Lemma~\ref{lem:chamberinv}), that every reflective candidate lies in a class, and the
  totals.
\end{itemize}
Its root enumeration is its own implementation of the following construction, which the
first checkers also use. PARI's \texttt{qfminim} is not used, since it is not guaranteed to
be exhaustive.

\emph{The exact enumeration of Lemma~\ref{lem:enum}.} Fix a $\ZZ$-basis of the lattice $L_n$ of Lemma~\ref{lem:enum} and write
$Q(y)=y^{\mathsf T}(A+\sqrt{\operatorname{disc}}\,B)\,y$ for $y\in\ZZ^6$, with $A,B$
rational symmetric $6\times6$ matrices; this is possible because every entry of $Q$ is
affine in $\sqrt{\operatorname{disc}}$. Let $s^-<\sqrt{\operatorname{disc}}<s^-+2^{-k}$
with $s^-\in\QQ$, and put
\[
Q^-=A+s^-B-2^{-k}\operatorname{diag}\Bigl(\textstyle\sum_{l}\lvert B_{pl}\rvert\Bigr)_{p=1,\dots,6}.
\]
Then $Q^-(y)\le Q(y)$ for every $y\in\RR^6$. Indeed, put $\epsilon=\sqrt{\operatorname{disc}}-s^-\in(0,2^{-k})$. Then
\[
\begin{aligned}
Q(y)-Q^-(y)&=\epsilon\,y^{\mathsf T}By+2^{-k}\sum_{p,l}\lvert B_{pl}\rvert\,y_p^2\\
&\ge2^{-k}\Bigl(\sum_{p,l}\lvert B_{pl}\rvert\,y_p^2-\sum_{p,l}\lvert B_{pl}\rvert\,\lvert y_py_l\rvert\Bigr)\ge0,
\end{aligned}
\]
where the last step uses $2\lvert y_py_l\rvert\le y_p^2+y_l^2$ and the symmetry of $B$, which
give $\sum_{p,l}\lvert B_{pl}\rvert\lvert y_py_l\rvert\le\sum_{p,l}\lvert B_{pl}\rvert y_p^2$.
As $k\to\infty$, $Q^-\to A+\sqrt{\operatorname{disc}}\,B$, which is positive definite, so $Q^-$
is positive definite for large $k$. This is checked exactly: every pivot of the rational
$LDL^{\mathsf T}$ decomposition of $Q^-$ must be positive, and $k$ is doubled until that
holds. Let $C\in\QQ$ be an upper bound for $(1+2\Delta)n+\sigma(n)$, obtained from the
same rational bounds for $\sqrt{\operatorname{disc}}$. Every root of norm $n$ with $\delta(r,v)\le\Delta$ then
satisfies $Q^-(y)\le Q(y)\le C$. We change the basis of $L_n$ by an LLL step
\cite{LLL1982}; any unimodular change of basis is valid, and the reduction affects only the
running time. Then we list all $y\in\ZZ^6$ with $Q^-(y)\le C$ by Fincke--Pohst
\cite{FinckePohst1985}. Write $Q^-(y)=\sum_iq_{ii}(y_i-c_i)^2$, with $c_i$ depending on
$y_{i+1},\dots,y_6$, by the exact $LDL^{\mathsf T}$ decomposition. The range of each $y_i$
is computed in integer arithmetic from $\lfloor\sqrt{\cdot}\rfloor+1$, which rounds
outwards, so the list contains every integer point of the ellipsoid. Every listed vector
is then checked exactly: root condition, norm and $\delta(r,v)\le\Delta$. (The
implementation may also round $Q^-$ down to a coarser rational grid before enumerating.
It rounds each entry to the nearest multiple of $2^{-b}$ and subtracts $6\cdot2^{-b}$ on
the diagonal. The difference is then diagonally dominant with positive diagonal, so the
rounded form is still at most $Q^-$, and positive definiteness is checked again.)
 Segments and
triangles are covered by finitely many balls, as in Section~\ref{sec:reflectivity}.
All checks pass, with the totals stated in Sections~\ref{sec:zsqrt2}, \ref{sec:zphi-results}
and~\ref{sec:zsqrt13}:
\begin{center}
\begin{tabular}{lrrrrr}
ring & candidates & reflective & non-reflective & classes & isometries\\\hline
$\ZZ[\sqrt2]$ & 2373 & 1280 & 1093 & 146 & 1134\\
$\ZZ[\varphi]$ & 2430 & 1140 & 1290 & 144 & 996\\
$\ZZ[\omega]$ & 811 & 365 & 446 & 39 & 326
\end{tabular}
\end{center}
The runs took 33, 20 and 18 minutes on one core of a laptop, and no single certificate took
more than a minute.
The re-check does not cover the completeness of the configuration and candidate stages, or
the local-simplicity filter; these rest on Lemmas~\ref{lem:ccprime} and~\ref{lem:hull} and
on the implementation.

\subsection{The list over $\ZZ[\varphi]$}\label{sec:fulllist}
The $144$ classes over $\ZZ[\varphi]$ (Theorem~\ref{thm:main}), ordered by number of sides.
For each class we give the cyclic sequence of chamber angles $\pi/m_i$, the cyclic sequence
of root norms $r_i^2$ (canonical generators, Section~\ref{sec:normalform}), the determinant
and the area of the chamber divided by $\pi$, $(n-2)-\sum_i1/m_i$. With the determinant
ideal, the angles and norms form the invariant $\iota$ of Lemma~\ref{lem:chamberinv}, which
identifies the class. A dagger marks the $38$ classes isometric to $\langle-d,1,1\rangle$,
$-d$ being the printed determinant. Gram matrices, simple roots, all members and the
isometries between them are in the supplementary data (Appendix~\ref{sec:code}).
{\scriptsize\setlength{\tabcolsep}{3pt}
\begin{longtable}{r>{\raggedright\arraybackslash}p{3.0cm}>{\raggedright\arraybackslash}p{5.0cm}ll}
\toprule
\# & angles $\pi/m_i$ & norms $r_i^2$ & $\det$ & area$/\pi$\\
\midrule\endhead
1 & (4,\allowbreak 2,\allowbreak 10) & ($2$,\allowbreak $1$,\allowbreak $4+2\varphi$) & $1-2\varphi^\dagger$ & $\tfrac{3}{20}$\\[1pt]
2 & (4,\allowbreak 5,\allowbreak 2) & ($1$,\allowbreak $2$,\allowbreak $2$) & $-\varphi^\dagger$ & $\tfrac{1}{20}$\\[1pt]
3 & (3,\allowbreak 10,\allowbreak 2) & ($2$,\allowbreak $2$,\allowbreak $4+2\varphi$) & $2-4\varphi$ & $\tfrac{1}{15}$\\[1pt]
4 & (5,\allowbreak 6,\allowbreak 2) & ($2$,\allowbreak $2$,\allowbreak $6$) & $-48-78\varphi$ & $\tfrac{2}{15}$\\[1pt]
5 & (4,\allowbreak 2,\allowbreak 2,\allowbreak 2) & ($1$,\allowbreak $2$,\allowbreak $2$,\allowbreak $2$) & $-2\varphi^\dagger$ & $\tfrac{1}{4}$\\[1pt]
6 & (3,\allowbreak 2,\allowbreak 2,\allowbreak 2) & ($2$,\allowbreak $2$,\allowbreak $1$,\allowbreak $2+\varphi$) & $-29-47\varphi$ & $\tfrac{1}{6}$\\[1pt]
7 & (6,\allowbreak 2,\allowbreak 2,\allowbreak 2) & ($2$,\allowbreak $6$,\allowbreak $1$,\allowbreak $3$) & $-24-39\varphi$ & $\tfrac{1}{3}$\\[1pt]
8 & (3,\allowbreak 2,\allowbreak 2,\allowbreak 2) & ($2$,\allowbreak $2$,\allowbreak $6+2\varphi$,\allowbreak $2$) & $-2-8\varphi$ & $\tfrac{1}{6}$\\[1pt]
9 & (3,\allowbreak 2,\allowbreak 2,\allowbreak 4) & ($2$,\allowbreak $2$,\allowbreak $6+4\varphi$,\allowbreak $1$) & $1-3\varphi^\dagger$ & $\tfrac{5}{12}$\\[1pt]
10 & (3,\allowbreak 4,\allowbreak 2,\allowbreak 2) & ($2$,\allowbreak $2$,\allowbreak $1$,\allowbreak $3+\varphi$) & $-1-4\varphi^\dagger$ & $\tfrac{5}{12}$\\[1pt]
11 & (4,\allowbreak 2,\allowbreak 4,\allowbreak 2) & ($1$,\allowbreak $2$,\allowbreak $1$,\allowbreak $2$) & $-3\varphi^\dagger$ & $\tfrac{1}{2}$\\[1pt]
12 & (5,\allowbreak 2,\allowbreak 2,\allowbreak 2) & ($2$,\allowbreak $2$,\allowbreak $1$,\allowbreak $3+2\varphi$) & $-131-212\varphi$ & $\tfrac{3}{10}$\\[1pt]
13 & (10,\allowbreak 2,\allowbreak 2,\allowbreak 2) & ($2$,\allowbreak $4+2\varphi$,\allowbreak $1$,\allowbreak $6+3\varphi$) & $-33-54\varphi$ & $\tfrac{2}{5}$\\[1pt]
14 & (5,\allowbreak 2,\allowbreak 2,\allowbreak 2) & ($2$,\allowbreak $2$,\allowbreak $6+2\varphi$,\allowbreak $1$) & $-254-411\varphi$ & $\tfrac{3}{10}$\\[1pt]
15 & (10,\allowbreak 2,\allowbreak 2,\allowbreak 2) & ($2$,\allowbreak $4+2\varphi$,\allowbreak $2$,\allowbreak $14+2\varphi$) & $-18-34\varphi$ & $\tfrac{2}{5}$\\[1pt]
16 & (5,\allowbreak 2,\allowbreak 2,\allowbreak 2) & ($2$,\allowbreak $2$,\allowbreak $8+2\varphi$,\allowbreak $2$) & $-1618-2618\varphi$ & $\tfrac{3}{10}$\\[1pt]
17 & (10,\allowbreak 2,\allowbreak 10,\allowbreak 2) & ($2$,\allowbreak $4+2\varphi$,\allowbreak $2$,\allowbreak $4+2\varphi$) & $-24-42\varphi$ & $\tfrac{4}{5}$\\[1pt]
18 & (3,\allowbreak 2,\allowbreak 3,\allowbreak 2) & ($2$,\allowbreak $2$,\allowbreak $2$,\allowbreak $2$) & $-14-24\varphi$ & $\tfrac{1}{3}$\\[1pt]
19 & (10,\allowbreak 2,\allowbreak 2,\allowbreak 2) & ($2$,\allowbreak $4+2\varphi$,\allowbreak $6+2\varphi$,\allowbreak $4+2\varphi$) & $-38-64\varphi$ & $\tfrac{2}{5}$\\[1pt]
20 & (5,\allowbreak 2,\allowbreak 5,\allowbreak 2) & ($2$,\allowbreak $2$,\allowbreak $2$,\allowbreak $2$) & $-142-230\varphi$ & $\tfrac{3}{5}$\\[1pt]
21 & (6,\allowbreak 2,\allowbreak 6,\allowbreak 2) & ($2$,\allowbreak $6$,\allowbreak $2$,\allowbreak $6$) & $-174-282\varphi$ & $\tfrac{2}{3}$\\[1pt]
22 & (3,\allowbreak 5,\allowbreak 3,\allowbreak 5) & ($2$,\allowbreak $2$,\allowbreak $2$,\allowbreak $2$) & $-70-114\varphi$ & $\tfrac{14}{15}$\\[1pt]
23 & (3,\allowbreak 5,\allowbreak 3,\allowbreak 5) & ($2$,\allowbreak $2$,\allowbreak $2$,\allowbreak $2$) & $-40-66\varphi$ & $\tfrac{14}{15}$\\[1pt]
24 & (2,\allowbreak 2,\allowbreak 2,\allowbreak 2,\allowbreak 2) & ($1$,\allowbreak $4+2\varphi$,\allowbreak $2$,\allowbreak $4+2\varphi$,\allowbreak $2$) & $-22-36\varphi$ & $\tfrac{1}{2}$\\[1pt]
25 & (10,\allowbreak 2,\allowbreak 2,\allowbreak 2,\allowbreak 2) & ($2$,\allowbreak $4+2\varphi$,\allowbreak $3+\varphi$,\allowbreak $1$,\allowbreak $14+12\varphi$) & $-19-32\varphi$ & $\tfrac{9}{10}$\\[1pt]
26 & (10,\allowbreak 2,\allowbreak 2,\allowbreak 2,\allowbreak 2) & ($2$,\allowbreak $4+2\varphi$,\allowbreak $8+2\varphi$,\allowbreak $4+2\varphi$,\allowbreak $2$) & $-124-202\varphi$ & $\tfrac{9}{10}$\\[1pt]
27 & (2,\allowbreak 2,\allowbreak 2,\allowbreak 2,\allowbreak 2) & ($2$,\allowbreak $2+\varphi$,\allowbreak $6+2\varphi$,\allowbreak $1$,\allowbreak $7+6\varphi$) & $-51-83\varphi$ & $\tfrac{1}{2}$\\[1pt]
28 & (5,\allowbreak 2,\allowbreak 2,\allowbreak 2,\allowbreak 2) & ($2$,\allowbreak $2$,\allowbreak $10+6\varphi$,\allowbreak $1$,\allowbreak $5+3\varphi$) & $-79-128\varphi$ & $\tfrac{4}{5}$\\[1pt]
29 & (3,\allowbreak 10,\allowbreak 2,\allowbreak 2,\allowbreak 2) & ($2$,\allowbreak $2$,\allowbreak $4+2\varphi$,\allowbreak $10+4\varphi$,\allowbreak $4+2\varphi$) & $-478-774\varphi$ & $\tfrac{16}{15}$\\[1pt]
30 & (5,\allowbreak 2,\allowbreak 2,\allowbreak 2,\allowbreak 2) & ($2$,\allowbreak $2$,\allowbreak $6+4\varphi$,\allowbreak $2$,\allowbreak $18+12\varphi$) & $-114-186\varphi$ & $\tfrac{4}{5}$\\[1pt]
31 & (6,\allowbreak 2,\allowbreak 2,\allowbreak 2,\allowbreak 2) & ($2$,\allowbreak $6$,\allowbreak $4+2\varphi$,\allowbreak $3$,\allowbreak $1$) & $-33-54\varphi$ & $\tfrac{5}{6}$\\[1pt]
32 & (3,\allowbreak 2,\allowbreak 2,\allowbreak 2,\allowbreak 2) & ($2$,\allowbreak $2$,\allowbreak $8+6\varphi$,\allowbreak $2$,\allowbreak $18+4\varphi$) & $-196-318\varphi$ & $\tfrac{2}{3}$\\[1pt]
33 & (3,\allowbreak 10,\allowbreak 2,\allowbreak 2,\allowbreak 2) & ($2$,\allowbreak $2$,\allowbreak $4+2\varphi$,\allowbreak $2$,\allowbreak $24+2\varphi$) & $-218-354\varphi$ & $\tfrac{16}{15}$\\[1pt]
34 & (4,\allowbreak 2,\allowbreak 2,\allowbreak 2,\allowbreak 2) & ($2$,\allowbreak $1$,\allowbreak $6$,\allowbreak $2+\varphi$,\allowbreak $3$) & $3-6\varphi^\dagger$ & $\tfrac{3}{4}$\\[1pt]
35 & (4,\allowbreak 2,\allowbreak 2,\allowbreak 2,\allowbreak 2) & ($1$,\allowbreak $2$,\allowbreak $2$,\allowbreak $2$,\allowbreak $2+\varphi$) & $2-4\varphi^\dagger$ & $\tfrac{3}{4}$\\[1pt]
36 & (10,\allowbreak 2,\allowbreak 2,\allowbreak 2,\allowbreak 2) & ($2$,\allowbreak $4+2\varphi$,\allowbreak $4+\varphi$,\allowbreak $1$,\allowbreak $9+7\varphi$) & $-1118-1809\varphi$ & $\tfrac{9}{10}$\\[1pt]
37 & (3,\allowbreak 5,\allowbreak 2,\allowbreak 2,\allowbreak 2) & ($2$,\allowbreak $2$,\allowbreak $2$,\allowbreak $14+10\varphi$,\allowbreak $2$) & $-634-1026\varphi$ & $\tfrac{29}{30}$\\[1pt]
38 & (6,\allowbreak 2,\allowbreak 2,\allowbreak 2,\allowbreak 2) & ($2$,\allowbreak $6$,\allowbreak $6+2\varphi$,\allowbreak $6$,\allowbreak $2$) & $-222-360\varphi$ & $\tfrac{5}{6}$\\[1pt]
39 & (2,\allowbreak 2,\allowbreak 2,\allowbreak 2,\allowbreak 2,\allowbreak 2) & ($2$,\allowbreak $2$,\allowbreak $10+4\varphi$,\allowbreak $2$,\allowbreak $2$,\allowbreak $10+4\varphi$) & $-132-214\varphi$ & $1$\\[1pt]
40 & (2,\allowbreak 2,\allowbreak 2,\allowbreak 2,\allowbreak 2,\allowbreak 2) & ($2$,\allowbreak $1$,\allowbreak $8+2\varphi$,\allowbreak $2$,\allowbreak $1$,\allowbreak $8+2\varphi$) & $-45-73\varphi$ & $1$\\[1pt]
41 & (2,\allowbreak 2,\allowbreak 2,\allowbreak 2,\allowbreak 2,\allowbreak 2) & ($1$,\allowbreak $6$,\allowbreak $2$,\allowbreak $6$,\allowbreak $2$,\allowbreak $3$) & $-126-204\varphi$ & $1$\\[1pt]
42 & (2,\allowbreak 2,\allowbreak 4,\allowbreak 2,\allowbreak 2,\allowbreak 4) & ($1$,\allowbreak $5+\varphi$,\allowbreak $2$,\allowbreak $1$,\allowbreak $5+\varphi$,\allowbreak $2$) & $-1-6\varphi^\dagger$ & $\tfrac{3}{2}$\\[1pt]
43 & (4,\allowbreak 2,\allowbreak 2,\allowbreak 2,\allowbreak 2,\allowbreak 2) & ($1$,\allowbreak $2$,\allowbreak $6+2\varphi$,\allowbreak $2$,\allowbreak $2$,\allowbreak $6+2\varphi$) & $-2-8\varphi^\dagger$ & $\tfrac{5}{4}$\\[1pt]
44 & (2,\allowbreak 2,\allowbreak 2,\allowbreak 2,\allowbreak 2,\allowbreak 2) & ($1$,\allowbreak $4+3\varphi$,\allowbreak $2$,\allowbreak $1$,\allowbreak $4+3\varphi$,\allowbreak $2$) & $-10-17\varphi$ & $1$\\[1pt]
45 & (4,\allowbreak 2,\allowbreak 2,\allowbreak 2,\allowbreak 2,\allowbreak 2) & ($2$,\allowbreak $1$,\allowbreak $3+2\varphi$,\allowbreak $4+2\varphi$,\allowbreak $1$,\allowbreak $14+2\varphi$) & $-1-8\varphi^\dagger$ & $\tfrac{5}{4}$\\[1pt]
46 & (4,\allowbreak 2,\allowbreak 2,\allowbreak 2,\allowbreak 2,\allowbreak 2) & ($1$,\allowbreak $2$,\allowbreak $1$,\allowbreak $10+4\varphi$,\allowbreak $2$,\allowbreak $5+2\varphi$) & $3-5\varphi^\dagger$ & $\tfrac{5}{4}$\\[1pt]
47 & (2,\allowbreak 2,\allowbreak 4,\allowbreak 2,\allowbreak 2,\allowbreak 4) & ($1$,\allowbreak $4+\varphi$,\allowbreak $2$,\allowbreak $1$,\allowbreak $4+\varphi$,\allowbreak $2$) & $-1-5\varphi^\dagger$ & $\tfrac{3}{2}$\\[1pt]
48 & (2,\allowbreak 2,\allowbreak 2,\allowbreak 2,\allowbreak 2,\allowbreak 2) & ($1$,\allowbreak $7+\varphi$,\allowbreak $2$,\allowbreak $1$,\allowbreak $6+4\varphi$,\allowbreak $2+\varphi$) & $-1241-2008\varphi$ & $1$\\[1pt]
49 & (5,\allowbreak 2,\allowbreak 2,\allowbreak 5,\allowbreak 2,\allowbreak 2) & ($2$,\allowbreak $2$,\allowbreak $14$,\allowbreak $2$,\allowbreak $2$,\allowbreak $14$) & $-294-476\varphi$ & $\tfrac{8}{5}$\\[1pt]
50 & (6,\allowbreak 2,\allowbreak 2,\allowbreak 6,\allowbreak 2,\allowbreak 2) & ($2$,\allowbreak $6$,\allowbreak $2$,\allowbreak $2$,\allowbreak $6$,\allowbreak $2$) & $-786-1272\varphi$ & $\tfrac{5}{3}$\\[1pt]
51 & (3,\allowbreak 2,\allowbreak 2,\allowbreak 3,\allowbreak 2,\allowbreak 2) & ($2$,\allowbreak $2$,\allowbreak $12+10\varphi$,\allowbreak $2$,\allowbreak $2$,\allowbreak $12+10\varphi$) & $-226-366\varphi$ & $\tfrac{4}{3}$\\[1pt]
52 & (4,\allowbreak 2,\allowbreak 2,\allowbreak 4,\allowbreak 2,\allowbreak 2) & ($1$,\allowbreak $2$,\allowbreak $8+6\varphi$,\allowbreak $1$,\allowbreak $2$,\allowbreak $8+6\varphi$) & $1-4\varphi^\dagger$ & $\tfrac{3}{2}$\\[1pt]
53 & (10,\allowbreak 2,\allowbreak 2,\allowbreak 10,\allowbreak 2,\allowbreak 2) & ($2$,\allowbreak $4+2\varphi$,\allowbreak $8+6\varphi$,\allowbreak $2$,\allowbreak $4+2\varphi$,\allowbreak $8+6\varphi$) & $-37-61\varphi$ & $\tfrac{9}{5}$\\[1pt]
54 & (4,\allowbreak 5,\allowbreak 2,\allowbreak 4,\allowbreak 5,\allowbreak 2) & ($1$,\allowbreak $2$,\allowbreak $2$,\allowbreak $1$,\allowbreak $2$,\allowbreak $2$) & $1-6\varphi^\dagger$ & $\tfrac{21}{10}$\\[1pt]
55 & (2,\allowbreak 2,\allowbreak 2,\allowbreak 2,\allowbreak 2,\allowbreak 2) & ($2$,\allowbreak $3+2\varphi$,\allowbreak $2+\varphi$,\allowbreak $2$,\allowbreak $3+2\varphi$,\allowbreak $2+\varphi$) & $-69-112\varphi$ & $1$\\[1pt]
56 & (3,\allowbreak 2,\allowbreak 2,\allowbreak 3,\allowbreak 2,\allowbreak 2) & ($2$,\allowbreak $2$,\allowbreak $12+2\varphi$,\allowbreak $2$,\allowbreak $2$,\allowbreak $12+2\varphi$) & $-46-76\varphi$ & $\tfrac{4}{3}$\\[1pt]
57 & (10,\allowbreak 2,\allowbreak 2,\allowbreak 10,\allowbreak 2,\allowbreak 2) & ($2$,\allowbreak $4+2\varphi$,\allowbreak $6+4\varphi$,\allowbreak $2$,\allowbreak $4+2\varphi$,\allowbreak $6+4\varphi$) & $-69-112\varphi$ & $\tfrac{9}{5}$\\[1pt]
58 & (4,\allowbreak 2,\allowbreak 2,\allowbreak 4,\allowbreak 2,\allowbreak 2) & ($2$,\allowbreak $1$,\allowbreak $5+4\varphi$,\allowbreak $2$,\allowbreak $1$,\allowbreak $5+4\varphi$) & $1-5\varphi^\dagger$ & $\tfrac{3}{2}$\\[1pt]
59 & (4,\allowbreak 2,\allowbreak 5,\allowbreak 4,\allowbreak 2,\allowbreak 5) & ($2$,\allowbreak $1$,\allowbreak $2$,\allowbreak $2$,\allowbreak $1$,\allowbreak $2$) & $-1-7\varphi^\dagger$ & $\tfrac{21}{10}$\\[1pt]
60 & (2,\allowbreak 2,\allowbreak 2,\allowbreak 2,\allowbreak 2,\allowbreak 2) & ($2$,\allowbreak $2$,\allowbreak $6+4\varphi$,\allowbreak $2$,\allowbreak $2$,\allowbreak $6+4\varphi$) & $-2482-4016\varphi$ & $1$\\[1pt]
61 & (3,\allowbreak 5,\allowbreak 2,\allowbreak 3,\allowbreak 5,\allowbreak 2) & ($2$,\allowbreak $2$,\allowbreak $2$,\allowbreak $2$,\allowbreak $2$,\allowbreak $2$) & $-430-696\varphi$ & $\tfrac{29}{15}$\\[1pt]
62 & (10,\allowbreak 2,\allowbreak 2,\allowbreak 10,\allowbreak 2,\allowbreak 2) & ($4+2\varphi$,\allowbreak $2$,\allowbreak $2$,\allowbreak $4+2\varphi$,\allowbreak $2$,\allowbreak $2$) & $-196-318\varphi$ & $\tfrac{9}{5}$\\[1pt]
63 & (2,\allowbreak 2,\allowbreak 2,\allowbreak 2,\allowbreak 2,\allowbreak 2,\allowbreak 2) & ($1$,\allowbreak $6+4\varphi$,\allowbreak $2$,\allowbreak $6+4\varphi$,\allowbreak $2$,\allowbreak $6+4\varphi$,\allowbreak $2$) & $-100-162\varphi$ & $\tfrac{3}{2}$\\[1pt]
64 & (5,\allowbreak 2,\allowbreak 2,\allowbreak 2,\allowbreak 2,\allowbreak 2,\allowbreak 2) & ($2$,\allowbreak $2$,\allowbreak $3$,\allowbreak $4+3\varphi$,\allowbreak $6$,\allowbreak $1$,\allowbreak $24+18\varphi$) & $-213-345\varphi$ & $\tfrac{9}{5}$\\[1pt]
65 & (2,\allowbreak 2,\allowbreak 2,\allowbreak 2,\allowbreak 2,\allowbreak 2,\allowbreak 5) & ($2$,\allowbreak $12+3\varphi$,\allowbreak $1$,\allowbreak $6$,\allowbreak $8+2\varphi$,\allowbreak $3$,\allowbreak $2$) & $-927-1500\varphi$ & $\tfrac{9}{5}$\\[1pt]
66 & (3,\allowbreak 2,\allowbreak 2,\allowbreak 2,\allowbreak 2,\allowbreak 2,\allowbreak 2) & ($2$,\allowbreak $2$,\allowbreak $6+2\varphi$,\allowbreak $8+2\varphi$,\allowbreak $2$,\allowbreak $6+2\varphi$,\allowbreak $8+2\varphi$) & $-1090-1764\varphi$ & $\tfrac{5}{3}$\\[1pt]
67 & (3,\allowbreak 2,\allowbreak 2,\allowbreak 2,\allowbreak 2,\allowbreak 2,\allowbreak 2) & ($2$,\allowbreak $2$,\allowbreak $1$,\allowbreak $4+2\varphi$,\allowbreak $4+3\varphi$,\allowbreak $1$,\allowbreak $9+2\varphi$) & $-1762-2851\varphi$ & $\tfrac{5}{3}$\\[1pt]
68 & (3,\allowbreak 2,\allowbreak 2,\allowbreak 2,\allowbreak 2,\allowbreak 2,\allowbreak 2) & ($2$,\allowbreak $2$,\allowbreak $14+2\varphi$,\allowbreak $6+2\varphi$,\allowbreak $4+2\varphi$,\allowbreak $6+2\varphi$,\allowbreak $14+2\varphi$) & $-638-1034\varphi$ & $\tfrac{5}{3}$\\[1pt]
69 & (2,\allowbreak 2,\allowbreak 2,\allowbreak 2,\allowbreak 2,\allowbreak 2,\allowbreak 2,\allowbreak 2) & ($1$,\allowbreak $12+6\varphi$,\allowbreak $2$,\allowbreak $12+6\varphi$,\allowbreak $2$,\allowbreak $12+6\varphi$,\allowbreak $2$,\allowbreak $2+\varphi$) & $-174-282\varphi$ & $2$\\[1pt]
70 & (2,\allowbreak 2,\allowbreak 2,\allowbreak 6,\allowbreak 2,\allowbreak 2,\allowbreak 2,\allowbreak 6) & ($6$,\allowbreak $2$,\allowbreak $24+18\varphi$,\allowbreak $2$,\allowbreak $6$,\allowbreak $2$,\allowbreak $24+18\varphi$,\allowbreak $2$) & $-162-264\varphi$ & $\tfrac{8}{3}$\\[1pt]
71 & (2,\allowbreak 2,\allowbreak 2,\allowbreak 2,\allowbreak 2,\allowbreak 2,\allowbreak 2,\allowbreak 2) & ($6+4\varphi$,\allowbreak $1$,\allowbreak $18+12\varphi$,\allowbreak $2$,\allowbreak $6+4\varphi$,\allowbreak $1$,\allowbreak $18+12\varphi$,\allowbreak $2$) & $-393-636\varphi$ & $2$\\[1pt]
72 & (2,\allowbreak 2,\allowbreak 2,\allowbreak 2,\allowbreak 2,\allowbreak 2,\allowbreak 2,\allowbreak 2) & ($2$,\allowbreak $9+3\varphi$,\allowbreak $1$,\allowbreak $3+\varphi$,\allowbreak $2$,\allowbreak $9+3\varphi$,\allowbreak $1$,\allowbreak $3+\varphi$) & $-1995-3228\varphi$ & $2$\\[1pt]
73 & (2,\allowbreak 2,\allowbreak 2,\allowbreak 2,\allowbreak 2,\allowbreak 2,\allowbreak 2,\allowbreak 2) & ($2$,\allowbreak $2+\varphi$,\allowbreak $1$,\allowbreak $12+6\varphi$,\allowbreak $2$,\allowbreak $2+\varphi$,\allowbreak $1$,\allowbreak $12+6\varphi$) & $-597-966\varphi$ & $2$\\[1pt]
74 & (3,\allowbreak 2,\allowbreak 2,\allowbreak 2,\allowbreak 3,\allowbreak 2,\allowbreak 2,\allowbreak 2) & ($2$,\allowbreak $2$,\allowbreak $10+8\varphi$,\allowbreak $1$,\allowbreak $2$,\allowbreak $2$,\allowbreak $10+8\varphi$,\allowbreak $1$) & $-241-390\varphi$ & $\tfrac{7}{3}$\\[1pt]
75 & (4,\allowbreak 2,\allowbreak 2,\allowbreak 2,\allowbreak 4,\allowbreak 2,\allowbreak 2,\allowbreak 2) & ($1$,\allowbreak $2$,\allowbreak $6+2\varphi$,\allowbreak $4+2\varphi$,\allowbreak $1$,\allowbreak $2$,\allowbreak $6+2\varphi$,\allowbreak $4+2\varphi$) & $1-7\varphi^\dagger$ & $\tfrac{5}{2}$\\[1pt]
76 & (2,\allowbreak 2,\allowbreak 2,\allowbreak 2,\allowbreak 2,\allowbreak 2,\allowbreak 2,\allowbreak 2) & ($2$,\allowbreak $3+\varphi$,\allowbreak $2+\varphi$,\allowbreak $1$,\allowbreak $2$,\allowbreak $3+\varphi$,\allowbreak $2+\varphi$,\allowbreak $1$) & $-351-568\varphi$ & $2$\\[1pt]
77 & (4,\allowbreak 2,\allowbreak 2,\allowbreak 2,\allowbreak 4,\allowbreak 2,\allowbreak 2,\allowbreak 2) & ($1$,\allowbreak $2$,\allowbreak $2$,\allowbreak $2$,\allowbreak $1$,\allowbreak $2$,\allowbreak $2$,\allowbreak $2$) & $-6\varphi^\dagger$ & $\tfrac{5}{2}$\\[1pt]
78 & (10,\allowbreak 2,\allowbreak 2,\allowbreak 2,\allowbreak 10,\allowbreak 2,\allowbreak 2,\allowbreak 2) & ($4+2\varphi$,\allowbreak $2$,\allowbreak $1$,\allowbreak $5+4\varphi$,\allowbreak $4+2\varphi$,\allowbreak $2$,\allowbreak $1$,\allowbreak $5+4\varphi$) & $-48-79\varphi$ & $\tfrac{14}{5}$\\[1pt]
79 & (4,\allowbreak 2,\allowbreak 2,\allowbreak 2,\allowbreak 4,\allowbreak 2,\allowbreak 2,\allowbreak 2) & ($2$,\allowbreak $1$,\allowbreak $6+2\varphi$,\allowbreak $3+2\varphi$,\allowbreak $2$,\allowbreak $1$,\allowbreak $6+2\varphi$,\allowbreak $3+2\varphi$) & $-11\varphi^\dagger$ & $\tfrac{5}{2}$\\[1pt]
80 & (4,\allowbreak 5,\allowbreak 2,\allowbreak 2,\allowbreak 4,\allowbreak 5,\allowbreak 2,\allowbreak 2) & ($1$,\allowbreak $2$,\allowbreak $2$,\allowbreak $14+8\varphi$,\allowbreak $1$,\allowbreak $2$,\allowbreak $2$,\allowbreak $14+8\varphi$) & $3-7\varphi^\dagger$ & $\tfrac{31}{10}$\\[1pt]
81 & (6,\allowbreak 2,\allowbreak 2,\allowbreak 2,\allowbreak 6,\allowbreak 2,\allowbreak 2,\allowbreak 2) & ($2$,\allowbreak $6$,\allowbreak $2$,\allowbreak $42+36\varphi$,\allowbreak $2$,\allowbreak $6$,\allowbreak $2$,\allowbreak $42+36\varphi$) & $-804-1302\varphi$ & $\tfrac{8}{3}$\\[1pt]
82 & (4,\allowbreak 2,\allowbreak 2,\allowbreak 2,\allowbreak 4,\allowbreak 2,\allowbreak 2,\allowbreak 2) & ($1$,\allowbreak $2$,\allowbreak $2$,\allowbreak $3+2\varphi$,\allowbreak $1$,\allowbreak $2$,\allowbreak $2$,\allowbreak $3+2\varphi$) & $2-6\varphi^\dagger$ & $\tfrac{5}{2}$\\[1pt]
83 & (4,\allowbreak 5,\allowbreak 2,\allowbreak 2,\allowbreak 4,\allowbreak 5,\allowbreak 2,\allowbreak 2) & ($1$,\allowbreak $2$,\allowbreak $2$,\allowbreak $14+6\varphi$,\allowbreak $1$,\allowbreak $2$,\allowbreak $2$,\allowbreak $14+6\varphi$) & $4-7\varphi^\dagger$ & $\tfrac{31}{10}$\\[1pt]
84 & (2,\allowbreak 2,\allowbreak 10,\allowbreak 2,\allowbreak 2,\allowbreak 2,\allowbreak 10,\allowbreak 2) & ($1$,\allowbreak $5+\varphi$,\allowbreak $4+2\varphi$,\allowbreak $2$,\allowbreak $1$,\allowbreak $5+\varphi$,\allowbreak $4+2\varphi$,\allowbreak $2$) & $-192-311\varphi$ & $\tfrac{14}{5}$\\[1pt]
85 & (2,\allowbreak 2,\allowbreak 3,\allowbreak 2,\allowbreak 2,\allowbreak 2,\allowbreak 3,\allowbreak 2) & ($2$,\allowbreak $16+2\varphi$,\allowbreak $2$,\allowbreak $2$,\allowbreak $2$,\allowbreak $16+2\varphi$,\allowbreak $2$,\allowbreak $2$) & $-2770-4482\varphi$ & $\tfrac{7}{3}$\\[1pt]
86 & (2,\allowbreak 2,\allowbreak 2,\allowbreak 2,\allowbreak 2,\allowbreak 2,\allowbreak 2,\allowbreak 2) & ($2$,\allowbreak $6+4\varphi$,\allowbreak $6+2\varphi$,\allowbreak $6+4\varphi$,\allowbreak $2$,\allowbreak $6+4\varphi$,\allowbreak $6+2\varphi$,\allowbreak $6+4\varphi$) & $-462-748\varphi$ & $2$\\[1pt]
87 & (10,\allowbreak 2,\allowbreak 2,\allowbreak 2,\allowbreak 10,\allowbreak 2,\allowbreak 2,\allowbreak 2) & ($2$,\allowbreak $4+2\varphi$,\allowbreak $10+8\varphi$,\allowbreak $4+2\varphi$,\allowbreak $2$,\allowbreak $4+2\varphi$,\allowbreak $10+8\varphi$,\allowbreak $4+2\varphi$) & $-254-412\varphi$ & $\tfrac{14}{5}$\\[1pt]
88 & (5,\allowbreak 2,\allowbreak 2,\allowbreak 2,\allowbreak 5,\allowbreak 2,\allowbreak 2,\allowbreak 2) & ($2$,\allowbreak $2$,\allowbreak $2$,\allowbreak $16+10\varphi$,\allowbreak $2$,\allowbreak $2$,\allowbreak $2$,\allowbreak $16+10\varphi$) & $-676-1094\varphi$ & $\tfrac{13}{5}$\\[1pt]
89 & (3,\allowbreak 2,\allowbreak 2,\allowbreak 2,\allowbreak 3,\allowbreak 2,\allowbreak 2,\allowbreak 2) & ($2$,\allowbreak $2$,\allowbreak $1$,\allowbreak $10+2\varphi$,\allowbreak $2$,\allowbreak $2$,\allowbreak $1$,\allowbreak $10+2\varphi$) & $-20-33\varphi$ & $\tfrac{7}{3}$\\[1pt]
90 & (10,\allowbreak 2,\allowbreak 2,\allowbreak 2,\allowbreak 10,\allowbreak 2,\allowbreak 2,\allowbreak 2) & ($2$,\allowbreak $4+2\varphi$,\allowbreak $10+2\varphi$,\allowbreak $4+2\varphi$,\allowbreak $2$,\allowbreak $4+2\varphi$,\allowbreak $10+2\varphi$,\allowbreak $4+2\varphi$) & $-1006-1628\varphi$ & $\tfrac{14}{5}$\\[1pt]
91 & (6,\allowbreak 2,\allowbreak 2,\allowbreak 2,\allowbreak 6,\allowbreak 2,\allowbreak 2,\allowbreak 2) & ($2$,\allowbreak $6$,\allowbreak $6+4\varphi$,\allowbreak $6$,\allowbreak $2$,\allowbreak $6$,\allowbreak $6+4\varphi$,\allowbreak $6$) & $-2844-4602\varphi$ & $\tfrac{8}{3}$\\[1pt]
92 & (2,\allowbreak 2,\allowbreak 2,\allowbreak 6,\allowbreak 2,\allowbreak 2,\allowbreak 2,\allowbreak 6) & ($2$,\allowbreak $6$,\allowbreak $8+2\varphi$,\allowbreak $6$,\allowbreak $2$,\allowbreak $6$,\allowbreak $8+2\varphi$,\allowbreak $6$) & $-1854-3000\varphi$ & $\tfrac{8}{3}$\\[1pt]
93 & (2,\allowbreak 2,\allowbreak 2,\allowbreak 2,\allowbreak 2,\allowbreak 2,\allowbreak 2,\allowbreak 2,\allowbreak 2) & ($1$,\allowbreak $14+12\varphi$,\allowbreak $2$,\allowbreak $14+12\varphi$,\allowbreak $2$,\allowbreak $14+12\varphi$,\allowbreak $2$,\allowbreak $3+\varphi$,\allowbreak $4+2\varphi$) & $-268-434\varphi$ & $\tfrac{5}{2}$\\[1pt]
94 & (2,\allowbreak 2,\allowbreak 2,\allowbreak 2,\allowbreak 2,\allowbreak 2,\allowbreak 2,\allowbreak 2,\allowbreak 2) & ($2$,\allowbreak $10+8\varphi$,\allowbreak $6+2\varphi$,\allowbreak $2$,\allowbreak $34+4\varphi$,\allowbreak $2$,\allowbreak $6+2\varphi$,\allowbreak $10+8\varphi$,\allowbreak $2$) & $-324-526\varphi$ & $\tfrac{5}{2}$\\[1pt]
95 & (2,\allowbreak 2,\allowbreak 2,\allowbreak 2,\allowbreak 2,\allowbreak 2,\allowbreak 2,\allowbreak 2,\allowbreak 2,\allowbreak 2) & ($2$,\allowbreak $3$,\allowbreak $6+2\varphi$,\allowbreak $6$,\allowbreak $1$,\allowbreak $2$,\allowbreak $3$,\allowbreak $6+2\varphi$,\allowbreak $6$,\allowbreak $1$) & $-111-180\varphi$ & $3$\\[1pt]
96 & (4,\allowbreak 6,\allowbreak 2,\allowbreak 2,\allowbreak 2,\allowbreak 4,\allowbreak 6,\allowbreak 2,\allowbreak 2,\allowbreak 2) & ($1$,\allowbreak $2$,\allowbreak $6$,\allowbreak $6+4\varphi$,\allowbreak $3$,\allowbreak $1$,\allowbreak $2$,\allowbreak $6$,\allowbreak $6+4\varphi$,\allowbreak $3$) & $3-9\varphi^\dagger$ & $\tfrac{25}{6}$\\[1pt]
97 & (3,\allowbreak 2,\allowbreak 2,\allowbreak 2,\allowbreak 2,\allowbreak 3,\allowbreak 2,\allowbreak 2,\allowbreak 2,\allowbreak 2) & ($2$,\allowbreak $2$,\allowbreak $12+10\varphi$,\allowbreak $1$,\allowbreak $6+5\varphi$,\allowbreak $2$,\allowbreak $2$,\allowbreak $12+10\varphi$,\allowbreak $1$,\allowbreak $6+5\varphi$) & $-296-479\varphi$ & $\tfrac{10}{3}$\\[1pt]
98 & (2,\allowbreak 2,\allowbreak 2,\allowbreak 2,\allowbreak 3,\allowbreak 2,\allowbreak 2,\allowbreak 2,\allowbreak 2,\allowbreak 3) & ($2$,\allowbreak $6+4\varphi$,\allowbreak $8+2\varphi$,\allowbreak $6+4\varphi$,\allowbreak $2$,\allowbreak $2$,\allowbreak $6+4\varphi$,\allowbreak $8+2\varphi$,\allowbreak $6+4\varphi$,\allowbreak $2$) & $-1472-2382\varphi$ & $\tfrac{10}{3}$\\[1pt]
99 & (3,\allowbreak 2,\allowbreak 2,\allowbreak 2,\allowbreak 2,\allowbreak 3,\allowbreak 2,\allowbreak 2,\allowbreak 2,\allowbreak 2) & ($2$,\allowbreak $2$,\allowbreak $8+2\varphi$,\allowbreak $4+2\varphi$,\allowbreak $1$,\allowbreak $2$,\allowbreak $2$,\allowbreak $8+2\varphi$,\allowbreak $4+2\varphi$,\allowbreak $1$) & $-23-39\varphi$ & $\tfrac{10}{3}$\\[1pt]
100 & (2,\allowbreak 2,\allowbreak 2,\allowbreak 2,\allowbreak 2,\allowbreak 2,\allowbreak 2,\allowbreak 2,\allowbreak 2,\allowbreak 2) & ($1$,\allowbreak $14+2\varphi$,\allowbreak $2$,\allowbreak $4+2\varphi$,\allowbreak $2$,\allowbreak $14+2\varphi$,\allowbreak $2$,\allowbreak $4+2\varphi$,\allowbreak $3+2\varphi$,\allowbreak $2$) & $-6498-10514\varphi$ & $3$\\[1pt]
101 & (5,\allowbreak 2,\allowbreak 2,\allowbreak 2,\allowbreak 2,\allowbreak 5,\allowbreak 2,\allowbreak 2,\allowbreak 2,\allowbreak 2) & ($2$,\allowbreak $2$,\allowbreak $8+6\varphi$,\allowbreak $6+2\varphi$,\allowbreak $8+6\varphi$,\allowbreak $2$,\allowbreak $2$,\allowbreak $8+6\varphi$,\allowbreak $6+2\varphi$,\allowbreak $8+6\varphi$) & $-94-156\varphi$ & $\tfrac{18}{5}$\\[1pt]
102 & (5,\allowbreak 2,\allowbreak 2,\allowbreak 2,\allowbreak 2,\allowbreak 5,\allowbreak 2,\allowbreak 2,\allowbreak 2,\allowbreak 2) & ($2$,\allowbreak $2$,\allowbreak $6+4\varphi$,\allowbreak $3+\varphi$,\allowbreak $1$,\allowbreak $2$,\allowbreak $2$,\allowbreak $6+4\varphi$,\allowbreak $3+\varphi$,\allowbreak $1$) & $-88-143\varphi$ & $\tfrac{18}{5}$\\[1pt]
103 & (2,\allowbreak 2,\allowbreak 2,\allowbreak 2,\allowbreak 2,\allowbreak 2,\allowbreak 2,\allowbreak 2,\allowbreak 2,\allowbreak 2) & ($2$,\allowbreak $5+3\varphi$,\allowbreak $2+\varphi$,\allowbreak $10+6\varphi$,\allowbreak $1$,\allowbreak $2$,\allowbreak $5+3\varphi$,\allowbreak $2+\varphi$,\allowbreak $10+6\varphi$,\allowbreak $1$) & $-1961-3173\varphi$ & $3$\\[1pt]
104 & (5,\allowbreak 6,\allowbreak 2,\allowbreak 2,\allowbreak 2,\allowbreak 5,\allowbreak 6,\allowbreak 2,\allowbreak 2,\allowbreak 2) & ($2$,\allowbreak $2$,\allowbreak $6$,\allowbreak $2$,\allowbreak $30+18\varphi$,\allowbreak $2$,\allowbreak $2$,\allowbreak $6$,\allowbreak $2$,\allowbreak $30+18\varphi$) & $-3252-5262\varphi$ & $\tfrac{64}{15}$\\[1pt]
105 & (4,\allowbreak 6,\allowbreak 2,\allowbreak 2,\allowbreak 2,\allowbreak 4,\allowbreak 6,\allowbreak 2,\allowbreak 2,\allowbreak 2) & ($1$,\allowbreak $2$,\allowbreak $6$,\allowbreak $3+\varphi$,\allowbreak $3$,\allowbreak $1$,\allowbreak $2$,\allowbreak $6$,\allowbreak $3+\varphi$,\allowbreak $3$) & $-3-12\varphi^\dagger$ & $\tfrac{25}{6}$\\[1pt]
106 & (2,\allowbreak 2,\allowbreak 5,\allowbreak 2,\allowbreak 2,\allowbreak 2,\allowbreak 2,\allowbreak 5,\allowbreak 2,\allowbreak 2) & ($1$,\allowbreak $8+7\varphi$,\allowbreak $2$,\allowbreak $2$,\allowbreak $16+14\varphi$,\allowbreak $1$,\allowbreak $8+7\varphi$,\allowbreak $2$,\allowbreak $2$,\allowbreak $16+14\varphi$) & $-155-251\varphi$ & $\tfrac{18}{5}$\\[1pt]
107 & (2,\allowbreak 2,\allowbreak 2,\allowbreak 2,\allowbreak 3,\allowbreak 2,\allowbreak 2,\allowbreak 2,\allowbreak 2,\allowbreak 3) & ($2$,\allowbreak $6+\varphi$,\allowbreak $1$,\allowbreak $12+2\varphi$,\allowbreak $2$,\allowbreak $2$,\allowbreak $6+\varphi$,\allowbreak $1$,\allowbreak $12+2\varphi$,\allowbreak $2$) & $-1097-1775\varphi$ & $\tfrac{10}{3}$\\[1pt]
108 & (2,\allowbreak 2,\allowbreak 2,\allowbreak 2,\allowbreak 2,\allowbreak 2,\allowbreak 2,\allowbreak 2,\allowbreak 2,\allowbreak 2) & ($2$,\allowbreak $3$,\allowbreak $3+2\varphi$,\allowbreak $6$,\allowbreak $1$,\allowbreak $2$,\allowbreak $3$,\allowbreak $3+2\varphi$,\allowbreak $6$,\allowbreak $1$) & $-393-636\varphi$ & $3$\\[1pt]
109 & (5,\allowbreak 6,\allowbreak 2,\allowbreak 2,\allowbreak 2,\allowbreak 5,\allowbreak 6,\allowbreak 2,\allowbreak 2,\allowbreak 2) & ($2$,\allowbreak $2$,\allowbreak $6$,\allowbreak $10+4\varphi$,\allowbreak $6$,\allowbreak $2$,\allowbreak $2$,\allowbreak $6$,\allowbreak $10+4\varphi$,\allowbreak $6$) & $-396-642\varphi$ & $\tfrac{64}{15}$\\[1pt]
110 & (2,\allowbreak 2,\allowbreak 2,\allowbreak 2,\allowbreak 2,\allowbreak 2,\allowbreak 2,\allowbreak 2,\allowbreak 2,\allowbreak 2) & ($2$,\allowbreak $2+\varphi$,\allowbreak $8+2\varphi$,\allowbreak $1$,\allowbreak $18+14\varphi$,\allowbreak $2$,\allowbreak $2+\varphi$,\allowbreak $8+2\varphi$,\allowbreak $1$,\allowbreak $18+14\varphi$) & $-163-264\varphi$ & $3$\\[1pt]
111 & (2,\allowbreak 2,\allowbreak 2,\allowbreak 2,\allowbreak 2,\allowbreak 2,\allowbreak 2,\allowbreak 2,\allowbreak 2,\allowbreak 2,\allowbreak 4) & ($1$,\allowbreak $6$,\allowbreak $4+2\varphi$,\allowbreak $6$,\allowbreak $4+2\varphi$,\allowbreak $6$,\allowbreak $4+2\varphi$,\allowbreak $3$,\allowbreak $2$,\allowbreak $2$,\allowbreak $2$) & $6-12\varphi^\dagger$ & $\tfrac{15}{4}$\\[1pt]
112 & (2,\allowbreak 2,\allowbreak 4,\allowbreak 2,\allowbreak 2,\allowbreak 2,\allowbreak 2,\allowbreak 2,\allowbreak 4,\allowbreak 2,\allowbreak 2,\allowbreak 2) & ($2$,\allowbreak $8+2\varphi$,\allowbreak $1$,\allowbreak $2$,\allowbreak $8+2\varphi$,\allowbreak $2$,\allowbreak $2$,\allowbreak $8+2\varphi$,\allowbreak $1$,\allowbreak $2$,\allowbreak $8+2\varphi$,\allowbreak $2$) & $-2-10\varphi^\dagger$ & $\tfrac{9}{2}$\\[1pt]
113 & (2,\allowbreak 2,\allowbreak 2,\allowbreak 2,\allowbreak 2,\allowbreak 2,\allowbreak 2,\allowbreak 2,\allowbreak 2,\allowbreak 2,\allowbreak 2,\allowbreak 2) & ($2$,\allowbreak $13+4\varphi$,\allowbreak $1$,\allowbreak $12+10\varphi$,\allowbreak $2+\varphi$,\allowbreak $6+5\varphi$,\allowbreak $2$,\allowbreak $13+4\varphi$,\allowbreak $1$,\allowbreak $12+10\varphi$,\allowbreak $2+\varphi$,\allowbreak $6+5\varphi$) & $-156-253\varphi$ & $4$\\[1pt]
114 & (4,\allowbreak 2,\allowbreak 2,\allowbreak 2,\allowbreak 2,\allowbreak 2,\allowbreak 4,\allowbreak 2,\allowbreak 2,\allowbreak 2,\allowbreak 2,\allowbreak 2) & ($2$,\allowbreak $1$,\allowbreak $18+16\varphi$,\allowbreak $2$,\allowbreak $9+8\varphi$,\allowbreak $1$,\allowbreak $2$,\allowbreak $1$,\allowbreak $18+16\varphi$,\allowbreak $2$,\allowbreak $9+8\varphi$,\allowbreak $1$) & $1-9\varphi^\dagger$ & $\tfrac{9}{2}$\\[1pt]
115 & (2,\allowbreak 2,\allowbreak 2,\allowbreak 4,\allowbreak 2,\allowbreak 2,\allowbreak 2,\allowbreak 2,\allowbreak 2,\allowbreak 4,\allowbreak 2,\allowbreak 2) & ($8+6\varphi$,\allowbreak $1$,\allowbreak $18+4\varphi$,\allowbreak $2$,\allowbreak $1$,\allowbreak $2+\varphi$,\allowbreak $8+6\varphi$,\allowbreak $1$,\allowbreak $18+4\varphi$,\allowbreak $2$,\allowbreak $1$,\allowbreak $2+\varphi$) & $-2-11\varphi^\dagger$ & $\tfrac{9}{2}$\\[1pt]
116 & (4,\allowbreak 2,\allowbreak 2,\allowbreak 2,\allowbreak 2,\allowbreak 2,\allowbreak 4,\allowbreak 2,\allowbreak 2,\allowbreak 2,\allowbreak 2,\allowbreak 2) & ($2$,\allowbreak $1$,\allowbreak $2$,\allowbreak $18+2\varphi$,\allowbreak $1$,\allowbreak $9+\varphi$,\allowbreak $2$,\allowbreak $1$,\allowbreak $2$,\allowbreak $18+2\varphi$,\allowbreak $1$,\allowbreak $9+\varphi$) & $-1-10\varphi^\dagger$ & $\tfrac{9}{2}$\\[1pt]
117 & (4,\allowbreak 2,\allowbreak 2,\allowbreak 2,\allowbreak 2,\allowbreak 2,\allowbreak 4,\allowbreak 2,\allowbreak 2,\allowbreak 2,\allowbreak 2,\allowbreak 2) & ($2$,\allowbreak $1$,\allowbreak $6+4\varphi$,\allowbreak $4+3\varphi$,\allowbreak $1$,\allowbreak $26+10\varphi$,\allowbreak $2$,\allowbreak $1$,\allowbreak $6+4\varphi$,\allowbreak $4+3\varphi$,\allowbreak $1$,\allowbreak $26+10\varphi$) & $8-13\varphi^\dagger$ & $\tfrac{9}{2}$\\[1pt]
118 & (10,\allowbreak 2,\allowbreak 2,\allowbreak 2,\allowbreak 2,\allowbreak 2,\allowbreak 10,\allowbreak 2,\allowbreak 2,\allowbreak 2,\allowbreak 2,\allowbreak 2) & ($4+2\varphi$,\allowbreak $2$,\allowbreak $3+\varphi$,\allowbreak $3$,\allowbreak $14+12\varphi$,\allowbreak $6$,\allowbreak $4+2\varphi$,\allowbreak $2$,\allowbreak $3+\varphi$,\allowbreak $3$,\allowbreak $14+12\varphi$,\allowbreak $6$) & $-2757-4461\varphi$ & $\tfrac{24}{5}$\\[1pt]
119 & (2,\allowbreak 2,\allowbreak 2,\allowbreak 2,\allowbreak 2,\allowbreak 2,\allowbreak 2,\allowbreak 2,\allowbreak 2,\allowbreak 2,\allowbreak 2,\allowbreak 2) & ($2$,\allowbreak $12+6\varphi$,\allowbreak $6+2\varphi$,\allowbreak $12+6\varphi$,\allowbreak $2$,\allowbreak $18+6\varphi$,\allowbreak $2$,\allowbreak $12+6\varphi$,\allowbreak $6+2\varphi$,\allowbreak $12+6\varphi$,\allowbreak $2$,\allowbreak $18+6\varphi$) & $-14436-23358\varphi$ & $4$\\[1pt]
120 & (10,\allowbreak 2,\allowbreak 2,\allowbreak 2,\allowbreak 2,\allowbreak 2,\allowbreak 10,\allowbreak 2,\allowbreak 2,\allowbreak 2,\allowbreak 2,\allowbreak 2) & ($2$,\allowbreak $4+2\varphi$,\allowbreak $1$,\allowbreak $5+2\varphi$,\allowbreak $4+2\varphi$,\allowbreak $10+4\varphi$,\allowbreak $2$,\allowbreak $4+2\varphi$,\allowbreak $1$,\allowbreak $5+2\varphi$,\allowbreak $4+2\varphi$,\allowbreak $10+4\varphi$) & $-91-148\varphi$ & $\tfrac{24}{5}$\\[1pt]
121 & (10,\allowbreak 2,\allowbreak 2,\allowbreak 2,\allowbreak 2,\allowbreak 2,\allowbreak 10,\allowbreak 2,\allowbreak 2,\allowbreak 2,\allowbreak 2,\allowbreak 2) & ($2$,\allowbreak $4+2\varphi$,\allowbreak $6$,\allowbreak $4+2\varphi$,\allowbreak $2$,\allowbreak $6+2\varphi$,\allowbreak $2$,\allowbreak $4+2\varphi$,\allowbreak $6$,\allowbreak $4+2\varphi$,\allowbreak $2$,\allowbreak $6+2\varphi$) & $-114-192\varphi$ & $\tfrac{24}{5}$\\[1pt]
122 & (2,\allowbreak 2,\allowbreak 2,\allowbreak 2,\allowbreak 2,\allowbreak 2,\allowbreak 2,\allowbreak 2,\allowbreak 2,\allowbreak 2,\allowbreak 2,\allowbreak 2) & ($2$,\allowbreak $6+\varphi$,\allowbreak $2+\varphi$,\allowbreak $12+2\varphi$,\allowbreak $1$,\allowbreak $13+9\varphi$,\allowbreak $2$,\allowbreak $6+\varphi$,\allowbreak $2+\varphi$,\allowbreak $12+2\varphi$,\allowbreak $1$,\allowbreak $13+9\varphi$) & $-1516-2453\varphi$ & $4$\\[1pt]
123 & (10,\allowbreak 2,\allowbreak 2,\allowbreak 2,\allowbreak 2,\allowbreak 2,\allowbreak 10,\allowbreak 2,\allowbreak 2,\allowbreak 2,\allowbreak 2,\allowbreak 2) & ($2$,\allowbreak $4+2\varphi$,\allowbreak $6$,\allowbreak $6+4\varphi$,\allowbreak $1$,\allowbreak $21+3\varphi$,\allowbreak $2$,\allowbreak $4+2\varphi$,\allowbreak $6$,\allowbreak $6+4\varphi$,\allowbreak $1$,\allowbreak $21+3\varphi$) & $-207-336\varphi$ & $\tfrac{24}{5}$\\[1pt]
124 & (2,\allowbreak 2,\allowbreak 2,\allowbreak 2,\allowbreak 2,\allowbreak 10,\allowbreak 2,\allowbreak 2,\allowbreak 2,\allowbreak 2,\allowbreak 2,\allowbreak 10) & ($4+2\varphi$,\allowbreak $6$,\allowbreak $14+2\varphi$,\allowbreak $6$,\allowbreak $4+2\varphi$,\allowbreak $2$,\allowbreak $4+2\varphi$,\allowbreak $6$,\allowbreak $14+2\varphi$,\allowbreak $6$,\allowbreak $4+2\varphi$,\allowbreak $2$) & $-2844-4602\varphi$ & $\tfrac{24}{5}$\\[1pt]
125 & (2,\allowbreak 2,\allowbreak 2,\allowbreak 2,\allowbreak 2,\allowbreak 4,\allowbreak 2,\allowbreak 2,\allowbreak 2,\allowbreak 2,\allowbreak 2,\allowbreak 4) & ($1$,\allowbreak $13+8\varphi$,\allowbreak $2$,\allowbreak $8+2\varphi$,\allowbreak $3+\varphi$,\allowbreak $2$,\allowbreak $1$,\allowbreak $13+8\varphi$,\allowbreak $2$,\allowbreak $8+2\varphi$,\allowbreak $3+\varphi$,\allowbreak $2$) & $5-13\varphi^\dagger$ & $\tfrac{9}{2}$\\[1pt]
126 & (2,\allowbreak 2,\allowbreak 2,\allowbreak 2,\allowbreak 2,\allowbreak 2,\allowbreak 2,\allowbreak 2,\allowbreak 2,\allowbreak 2,\allowbreak 2,\allowbreak 2,\allowbreak 2) & ($1$,\allowbreak $18+14\varphi$,\allowbreak $2$,\allowbreak $8+2\varphi$,\allowbreak $2$,\allowbreak $18+14\varphi$,\allowbreak $2$,\allowbreak $8+2\varphi$,\allowbreak $2$,\allowbreak $18+14\varphi$,\allowbreak $2$,\allowbreak $8+2\varphi$,\allowbreak $2+\varphi$) & $-2236-3618\varphi$ & $\tfrac{9}{2}$\\[1pt]
127 & (2,\allowbreak 2,\allowbreak 2,\allowbreak 2,\allowbreak 2,\allowbreak 2,\allowbreak 2,\allowbreak 2,\allowbreak 2,\allowbreak 2,\allowbreak 2,\allowbreak 2,\allowbreak 2,\allowbreak 2) & ($1$,\allowbreak $6+4\varphi$,\allowbreak $4+2\varphi$,\allowbreak $6+4\varphi$,\allowbreak $4+2\varphi$,\allowbreak $6+4\varphi$,\allowbreak $4+2\varphi$,\allowbreak $1$,\allowbreak $6+4\varphi$,\allowbreak $4+2\varphi$,\allowbreak $6+4\varphi$,\allowbreak $4+2\varphi$,\allowbreak $6+4\varphi$,\allowbreak $4+2\varphi$) & $-362-586\varphi$ & $5$\\[1pt]
128 & (2,\allowbreak 2,\allowbreak 2,\allowbreak 2,\allowbreak 2,\allowbreak 2,\allowbreak 2,\allowbreak 2,\allowbreak 2,\allowbreak 2,\allowbreak 2,\allowbreak 2,\allowbreak 2,\allowbreak 2) & ($2$,\allowbreak $6$,\allowbreak $2+\varphi$,\allowbreak $3$,\allowbreak $1$,\allowbreak $2$,\allowbreak $6$,\allowbreak $2$,\allowbreak $6$,\allowbreak $2+\varphi$,\allowbreak $3$,\allowbreak $1$,\allowbreak $2$,\allowbreak $6$) & $-456-738\varphi$ & $5$\\[1pt]
129 & (3,\allowbreak 2,\allowbreak 2,\allowbreak 2,\allowbreak 2,\allowbreak 2,\allowbreak 2,\allowbreak 3,\allowbreak 2,\allowbreak 2,\allowbreak 2,\allowbreak 2,\allowbreak 2,\allowbreak 2) & ($2$,\allowbreak $2$,\allowbreak $5+2\varphi$,\allowbreak $2+\varphi$,\allowbreak $1$,\allowbreak $10+4\varphi$,\allowbreak $2+\varphi$,\allowbreak $2$,\allowbreak $2$,\allowbreak $5+2\varphi$,\allowbreak $2+\varphi$,\allowbreak $1$,\allowbreak $10+4\varphi$,\allowbreak $2+\varphi$) & $-91-148\varphi$ & $\tfrac{16}{3}$\\[1pt]
130 & (3,\allowbreak 4,\allowbreak 2,\allowbreak 2,\allowbreak 2,\allowbreak 2,\allowbreak 2,\allowbreak 3,\allowbreak 4,\allowbreak 2,\allowbreak 2,\allowbreak 2,\allowbreak 2,\allowbreak 2) & ($2$,\allowbreak $2$,\allowbreak $1$,\allowbreak $8+\varphi$,\allowbreak $2$,\allowbreak $1$,\allowbreak $16+2\varphi$,\allowbreak $2$,\allowbreak $2$,\allowbreak $1$,\allowbreak $8+\varphi$,\allowbreak $2$,\allowbreak $1$,\allowbreak $16+2\varphi$) & $-1-9\varphi^\dagger$ & $\tfrac{35}{6}$\\[1pt]
131 & (5,\allowbreak 2,\allowbreak 2,\allowbreak 2,\allowbreak 2,\allowbreak 2,\allowbreak 2,\allowbreak 5,\allowbreak 2,\allowbreak 2,\allowbreak 2,\allowbreak 2,\allowbreak 2,\allowbreak 2) & ($2$,\allowbreak $2$,\allowbreak $6+2\varphi$,\allowbreak $10+2\varphi$,\allowbreak $2$,\allowbreak $6+2\varphi$,\allowbreak $10+2\varphi$,\allowbreak $2$,\allowbreak $2$,\allowbreak $6+2\varphi$,\allowbreak $10+2\varphi$,\allowbreak $2$,\allowbreak $6+2\varphi$,\allowbreak $10+2\varphi$) & $-186-304\varphi$ & $\tfrac{28}{5}$\\[1pt]
132 & (2,\allowbreak 2,\allowbreak 2,\allowbreak 2,\allowbreak 2,\allowbreak 2,\allowbreak 2,\allowbreak 2,\allowbreak 2,\allowbreak 2,\allowbreak 2,\allowbreak 2,\allowbreak 2,\allowbreak 2) & ($2$,\allowbreak $8+6\varphi$,\allowbreak $1$,\allowbreak $2$,\allowbreak $8+6\varphi$,\allowbreak $2$,\allowbreak $8+6\varphi$,\allowbreak $2$,\allowbreak $8+6\varphi$,\allowbreak $1$,\allowbreak $2$,\allowbreak $8+6\varphi$,\allowbreak $2$,\allowbreak $8+6\varphi$) & $-142-230\varphi$ & $5$\\[1pt]
133 & (2,\allowbreak 2,\allowbreak 2,\allowbreak 2,\allowbreak 2,\allowbreak 2,\allowbreak 2,\allowbreak 2,\allowbreak 2,\allowbreak 2,\allowbreak 2,\allowbreak 2,\allowbreak 2,\allowbreak 2) & ($4+2\varphi$,\allowbreak $9+6\varphi$,\allowbreak $1$,\allowbreak $14+2\varphi$,\allowbreak $2$,\allowbreak $6+3\varphi$,\allowbreak $3+2\varphi$,\allowbreak $4+2\varphi$,\allowbreak $9+6\varphi$,\allowbreak $1$,\allowbreak $14+2\varphi$,\allowbreak $2$,\allowbreak $6+3\varphi$,\allowbreak $3+2\varphi$) & $-1422-2301\varphi$ & $5$\\[1pt]
134 & (2,\allowbreak 2,\allowbreak 2,\allowbreak 2,\allowbreak 2,\allowbreak 2,\allowbreak 2,\allowbreak 2,\allowbreak 2,\allowbreak 2,\allowbreak 2,\allowbreak 2,\allowbreak 2,\allowbreak 2,\allowbreak 2,\allowbreak 2) & ($1$,\allowbreak $6+2\varphi$,\allowbreak $4+2\varphi$,\allowbreak $2$,\allowbreak $4+2\varphi$,\allowbreak $6+2\varphi$,\allowbreak $4+2\varphi$,\allowbreak $2$,\allowbreak $1$,\allowbreak $6+2\varphi$,\allowbreak $4+2\varphi$,\allowbreak $2$,\allowbreak $4+2\varphi$,\allowbreak $6+2\varphi$,\allowbreak $4+2\varphi$,\allowbreak $2$) & $-702-1136\varphi$ & $6$\\[1pt]
135 & (2,\allowbreak 2,\allowbreak 2,\allowbreak 2,\allowbreak 2,\allowbreak 2,\allowbreak 2,\allowbreak 2,\allowbreak 2,\allowbreak 2,\allowbreak 2,\allowbreak 2,\allowbreak 2,\allowbreak 2,\allowbreak 2,\allowbreak 2) & ($2$,\allowbreak $7+\varphi$,\allowbreak $6+2\varphi$,\allowbreak $1$,\allowbreak $7+6\varphi$,\allowbreak $6+4\varphi$,\allowbreak $2+\varphi$,\allowbreak $11$,\allowbreak $2$,\allowbreak $7+\varphi$,\allowbreak $6+2\varphi$,\allowbreak $1$,\allowbreak $7+6\varphi$,\allowbreak $6+4\varphi$,\allowbreak $2+\varphi$,\allowbreak $11$) & $-836-1353\varphi$ & $6$\\[1pt]
136 & (6,\allowbreak 2,\allowbreak 2,\allowbreak 2,\allowbreak 2,\allowbreak 2,\allowbreak 2,\allowbreak 2,\allowbreak 6,\allowbreak 2,\allowbreak 2,\allowbreak 2,\allowbreak 2,\allowbreak 2,\allowbreak 2,\allowbreak 2) & ($2$,\allowbreak $6$,\allowbreak $6+2\varphi$,\allowbreak $1$,\allowbreak $4+2\varphi$,\allowbreak $3$,\allowbreak $1$,\allowbreak $21+18\varphi$,\allowbreak $2$,\allowbreak $6$,\allowbreak $6+2\varphi$,\allowbreak $1$,\allowbreak $4+2\varphi$,\allowbreak $3$,\allowbreak $1$,\allowbreak $21+18\varphi$) & $-402-651\varphi$ & $\tfrac{20}{3}$\\[1pt]
137 & (6,\allowbreak 2,\allowbreak 2,\allowbreak 2,\allowbreak 2,\allowbreak 2,\allowbreak 2,\allowbreak 2,\allowbreak 6,\allowbreak 2,\allowbreak 2,\allowbreak 2,\allowbreak 2,\allowbreak 2,\allowbreak 2,\allowbreak 2) & ($2$,\allowbreak $6$,\allowbreak $14+2\varphi$,\allowbreak $3$,\allowbreak $4+2\varphi$,\allowbreak $1$,\allowbreak $3$,\allowbreak $3+2\varphi$,\allowbreak $2$,\allowbreak $6$,\allowbreak $14+2\varphi$,\allowbreak $3$,\allowbreak $4+2\varphi$,\allowbreak $1$,\allowbreak $3$,\allowbreak $3+2\varphi$) & $-1422-2301\varphi$ & $\tfrac{20}{3}$\\[1pt]
138 & (4,\allowbreak 2,\allowbreak 2,\allowbreak 2,\allowbreak 2,\allowbreak 2,\allowbreak 2,\allowbreak 2,\allowbreak 2,\allowbreak 4,\allowbreak 2,\allowbreak 2,\allowbreak 2,\allowbreak 2,\allowbreak 2,\allowbreak 2,\allowbreak 2,\allowbreak 2) & ($1$,\allowbreak $2$,\allowbreak $10+8\varphi$,\allowbreak $2$,\allowbreak $2$,\allowbreak $10+8\varphi$,\allowbreak $2$,\allowbreak $2$,\allowbreak $10+8\varphi$,\allowbreak $1$,\allowbreak $2$,\allowbreak $10+8\varphi$,\allowbreak $2$,\allowbreak $2$,\allowbreak $10+8\varphi$,\allowbreak $2$,\allowbreak $2$,\allowbreak $10+8\varphi$) & $2-10\varphi^\dagger$ & $\tfrac{15}{2}$\\[1pt]
139 & (2,\allowbreak 2,\allowbreak 2,\allowbreak 2,\allowbreak 2,\allowbreak 2,\allowbreak 2,\allowbreak 2,\allowbreak 4,\allowbreak 2,\allowbreak 2,\allowbreak 2,\allowbreak 2,\allowbreak 2,\allowbreak 2,\allowbreak 2,\allowbreak 2,\allowbreak 4) & ($1$,\allowbreak $10+2\varphi$,\allowbreak $2$,\allowbreak $2$,\allowbreak $10+2\varphi$,\allowbreak $2$,\allowbreak $2$,\allowbreak $10+2\varphi$,\allowbreak $2$,\allowbreak $1$,\allowbreak $10+2\varphi$,\allowbreak $2$,\allowbreak $2$,\allowbreak $10+2\varphi$,\allowbreak $2$,\allowbreak $2$,\allowbreak $10+2\varphi$,\allowbreak $2$) & $-2-12\varphi^\dagger$ & $\tfrac{15}{2}$\\[1pt]
140 & (4,\allowbreak 2,\allowbreak 2,\allowbreak 2,\allowbreak 2,\allowbreak 2,\allowbreak 2,\allowbreak 2,\allowbreak 2,\allowbreak 4,\allowbreak 2,\allowbreak 2,\allowbreak 2,\allowbreak 2,\allowbreak 2,\allowbreak 2,\allowbreak 2,\allowbreak 2) & ($2$,\allowbreak $1$,\allowbreak $2$,\allowbreak $5+2\varphi$,\allowbreak $1$,\allowbreak $10+4\varphi$,\allowbreak $2$,\allowbreak $2$,\allowbreak $10+4\varphi$,\allowbreak $2$,\allowbreak $1$,\allowbreak $2$,\allowbreak $5+2\varphi$,\allowbreak $1$,\allowbreak $10+4\varphi$,\allowbreak $2$,\allowbreak $2$,\allowbreak $10+4\varphi$) & $6-10\varphi^\dagger$ & $\tfrac{15}{2}$\\[1pt]
141 & (4,\allowbreak 2,\allowbreak 2,\allowbreak 2,\allowbreak 2,\allowbreak 2,\allowbreak 2,\allowbreak 2,\allowbreak 2,\allowbreak 4,\allowbreak 2,\allowbreak 2,\allowbreak 2,\allowbreak 2,\allowbreak 2,\allowbreak 2,\allowbreak 2,\allowbreak 2) & ($1$,\allowbreak $2$,\allowbreak $6+4\varphi$,\allowbreak $2$,\allowbreak $2$,\allowbreak $6+4\varphi$,\allowbreak $2+\varphi$,\allowbreak $2$,\allowbreak $7+\varphi$,\allowbreak $1$,\allowbreak $2$,\allowbreak $6+4\varphi$,\allowbreak $2$,\allowbreak $2$,\allowbreak $6+4\varphi$,\allowbreak $2+\varphi$,\allowbreak $2$,\allowbreak $7+\varphi$) & $-2-16\varphi^\dagger$ & $\tfrac{15}{2}$\\[1pt]
142 & (4,\allowbreak 2,\allowbreak 2,\allowbreak 2,\allowbreak 2,\allowbreak 2,\allowbreak 2,\allowbreak 2,\allowbreak 2,\allowbreak 4,\allowbreak 2,\allowbreak 2,\allowbreak 2,\allowbreak 2,\allowbreak 2,\allowbreak 2,\allowbreak 2,\allowbreak 2) & ($2$,\allowbreak $1$,\allowbreak $10+4\varphi$,\allowbreak $6+2\varphi$,\allowbreak $5+2\varphi$,\allowbreak $2$,\allowbreak $6+2\varphi$,\allowbreak $1$,\allowbreak $17+13\varphi$,\allowbreak $2$,\allowbreak $1$,\allowbreak $10+4\varphi$,\allowbreak $6+2\varphi$,\allowbreak $5+2\varphi$,\allowbreak $2$,\allowbreak $6+2\varphi$,\allowbreak $1$,\allowbreak $17+13\varphi$) & $4-17\varphi^\dagger$ & $\tfrac{15}{2}$\\[1pt]
143 & (10,\allowbreak 2,\allowbreak 2,\allowbreak 2,\allowbreak 2,\allowbreak 2,\allowbreak 2,\allowbreak 2,\allowbreak 2,\allowbreak 10,\allowbreak 2,\allowbreak 2,\allowbreak 2,\allowbreak 2,\allowbreak 2,\allowbreak 2,\allowbreak 2,\allowbreak 2) & ($2$,\allowbreak $4+2\varphi$,\allowbreak $1$,\allowbreak $19+2\varphi$,\allowbreak $2$,\allowbreak $1$,\allowbreak $8+5\varphi$,\allowbreak $4+2\varphi$,\allowbreak $16+10\varphi$,\allowbreak $2$,\allowbreak $4+2\varphi$,\allowbreak $1$,\allowbreak $19+2\varphi$,\allowbreak $2$,\allowbreak $1$,\allowbreak $8+5\varphi$,\allowbreak $4+2\varphi$,\allowbreak $16+10\varphi$) & $-178-289\varphi$ & $\tfrac{39}{5}$\\[1pt]
144 & (2,\allowbreak 2,\allowbreak 2,\allowbreak 2,\allowbreak 2,\allowbreak 2,\allowbreak 2,\allowbreak 2,\allowbreak 2,\allowbreak 2,\allowbreak 2,\allowbreak 2,\allowbreak 2,\allowbreak 2,\allowbreak 2,\allowbreak 2,\allowbreak 2,\allowbreak 2,\allowbreak 2,\allowbreak 2,\allowbreak 2,\allowbreak 2,\allowbreak 2,\allowbreak 2) & ($1$,\allowbreak $18+6\varphi$,\allowbreak $2$,\allowbreak $6+2\varphi$,\allowbreak $2$,\allowbreak $18+6\varphi$,\allowbreak $2$,\allowbreak $6+2\varphi$,\allowbreak $2$,\allowbreak $18+6\varphi$,\allowbreak $2$,\allowbreak $6+2\varphi$,\allowbreak $1$,\allowbreak $18+6\varphi$,\allowbreak $2$,\allowbreak $6+2\varphi$,\allowbreak $2$,\allowbreak $18+6\varphi$,\allowbreak $2$,\allowbreak $6+2\varphi$,\allowbreak $2$,\allowbreak $18+6\varphi$,\allowbreak $2$,\allowbreak $6+2\varphi$) & $-3990-6456\varphi$ & $10$\\[1pt]
\bottomrule
\end{longtable}

}

\subsection{The two new classes over $\ZZ[\sqrt2]$}\label{sec:zsqrt2-new}
The two classes of Section~\ref{sec:zsqrt2} that match no entry of Mark's list, with the
Gram matrix of the class representative and its simple roots $r_i$ in cyclic order, in the
coordinates of $G$. The column $r_i^2$ gives the root norms modulo unit squares (as in
Appendix~\ref{sec:fulllist}), and $m_i$ the angle $\pi/m_i$ between the sides $i$ and $i+1$.
Both certificates (Propositions~\ref{prop:polygon} and~\ref{prop:chamber}) hold.

\medskip\noindent\emph{Quadrilateral}, $\det=4-5\sqrt2$,
\[G=\begin{pmatrix}2-\sqrt2&3-2\sqrt2&-14+9\sqrt2\\3-2\sqrt2&6-4\sqrt2&-28+18\sqrt2\\-14+9\sqrt2&-28+18\sqrt2&124-87\sqrt2\end{pmatrix}:\]
\begin{center}\small
\begin{tabular}{clcc}
\toprule
$i$ & $r_i$ & $r_i^2$ & $m_i$\\
\midrule
1 & $(-2,\ 1,\ 0)$ & $2$ & 8\\
2 & $(1,\ 0,\ 0)$ & $2+\sqrt2$ & 2\\
3 & $(1+\sqrt2,\ 2-2\sqrt2,\ 1)$ & $2$ & 8\\
4 & $(0,\ 1,\ 3+2\sqrt2)$ & $2+\sqrt2$ & 2\\
\bottomrule
\end{tabular}
\end{center}

\noindent\emph{Hexagon}, $\det=-9-7\sqrt2$,
\[G=\begin{pmatrix}1&1&1-3\sqrt2\\1&2&2-6\sqrt2\\1-3\sqrt2&2-6\sqrt2&29-19\sqrt2\end{pmatrix}:\]
\begin{center}\small
\begin{tabular}{clcc}
\toprule
$i$ & $r_i$ & $r_i^2$ & $m_i$\\
\midrule
1 & $(-2,\ 1,\ 0)$ & $2$ & 4\\
2 & $(1,\ 0,\ 0)$ & $1$ & 2\\
3 & $(5+4\sqrt2,\ -2\sqrt2,\ 1+\sqrt2)$ & $2+\sqrt2$ & 8\\
4 & $(2+\sqrt2,\ 3-3\sqrt2,\ \sqrt2)$ & $2$ & 4\\
5 & $(1+\sqrt2,\ -2+\sqrt2,\ 2+\sqrt2)$ & $1$ & 2\\
6 & $(1+\sqrt2,\ 2-\sqrt2,\ 5+4\sqrt2)$ & $2+\sqrt2$ & 8\\
\bottomrule
\end{tabular}
\end{center}

\subsection{The list over $\ZZ[\omega]$}\label{sec:list13}
The $39$ classes of Theorem~\ref{thm:main13}, in the format of
Appendix~\ref{sec:fulllist} ($\omega=\frac{1+\sqrt{13}}2$); $13$ are diagonal.
{\scriptsize\setlength{\tabcolsep}{3pt}
\begin{longtable}{r>{\raggedright\arraybackslash}p{3.0cm}>{\raggedright\arraybackslash}p{5.0cm}ll}
\toprule
\# & angles $\pi/m_i$ & norms $r_i^2$ & $\det$ & area$/\pi$\\
\midrule\endhead
1 & (6,\allowbreak 2,\allowbreak 6,\allowbreak 2) & ($2$,\allowbreak $6$,\allowbreak $2$,\allowbreak $6$) & $-6-6\omega$ & $\tfrac{2}{3}$\\[1pt]
2 & (3,\allowbreak 2,\allowbreak 2,\allowbreak 4) & ($2$,\allowbreak $2$,\allowbreak $2+\omega$,\allowbreak $1$) & $1-\omega^\dagger$ & $\tfrac{5}{12}$\\[1pt]
3 & (4,\allowbreak 2,\allowbreak 2,\allowbreak 2) & ($1$,\allowbreak $2$,\allowbreak $3+2\omega$,\allowbreak $4+2\omega$) & $-3-3\omega^\dagger$ & $\tfrac{1}{4}$\\[1pt]
4 & (3,\allowbreak 2,\allowbreak 4,\allowbreak 2) & ($6+4\omega$,\allowbreak $6+4\omega$,\allowbreak $2$,\allowbreak $1$) & $-\omega^\dagger$ & $\tfrac{5}{12}$\\[1pt]
5 & (6,\allowbreak 2,\allowbreak 2,\allowbreak 2) & ($4+2\omega$,\allowbreak $6+4\omega$,\allowbreak $2$,\allowbreak $6+4\omega$) & $-6-6\omega$ & $\tfrac{1}{3}$\\[1pt]
6 & (4,\allowbreak 2,\allowbreak 4,\allowbreak 2) & ($1$,\allowbreak $2$,\allowbreak $1$,\allowbreak $2$) & $-1-\omega^\dagger$ & $\tfrac{1}{2}$\\[1pt]
7 & (3,\allowbreak 2,\allowbreak 2,\allowbreak 2) & ($4+2\omega$,\allowbreak $4+2\omega$,\allowbreak $2$,\allowbreak $2$) & $-112-86\omega$ & $\tfrac{1}{6}$\\[1pt]
8 & (3,\allowbreak 2,\allowbreak 3,\allowbreak 2) & ($2$,\allowbreak $2$,\allowbreak $2$,\allowbreak $2$) & $18-8\omega$ & $\tfrac{1}{3}$\\[1pt]
9 & (6,\allowbreak 2,\allowbreak 2,\allowbreak 2,\allowbreak 2) & ($2$,\allowbreak $6$,\allowbreak $1$,\allowbreak $3+2\omega$,\allowbreak $2+\omega$) & $6-3\omega$ & $\tfrac{5}{6}$\\[1pt]
10 & (6,\allowbreak 2,\allowbreak 2,\allowbreak 2,\allowbreak 2) & ($6+4\omega$,\allowbreak $4+2\omega$,\allowbreak $2$,\allowbreak $3$,\allowbreak $1$) & $6-3\omega$ & $\tfrac{5}{6}$\\[1pt]
11 & (4,\allowbreak 2,\allowbreak 2,\allowbreak 2,\allowbreak 2,\allowbreak 2) & ($1$,\allowbreak $2$,\allowbreak $4+2\omega$,\allowbreak $2$,\allowbreak $2$,\allowbreak $4+2\omega$) & $2-2\omega^\dagger$ & $\tfrac{5}{4}$\\[1pt]
12 & (2,\allowbreak 2,\allowbreak 6,\allowbreak 2,\allowbreak 2,\allowbreak 2) & ($2$,\allowbreak $36+26\omega$,\allowbreak $4+2\omega$,\allowbreak $6+4\omega$,\allowbreak $4+2\omega$,\allowbreak $36+26\omega$) & $-492-378\omega$ & $\tfrac{4}{3}$\\[1pt]
13 & (2,\allowbreak 2,\allowbreak 2,\allowbreak 2,\allowbreak 2,\allowbreak 2) & ($2$,\allowbreak $12+2\omega$,\allowbreak $4+2\omega$,\allowbreak $10+6\omega$,\allowbreak $4+2\omega$,\allowbreak $12+2\omega$) & $-930-714\omega$ & $1$\\[1pt]
14 & (2,\allowbreak 2,\allowbreak 2,\allowbreak 2,\allowbreak 2,\allowbreak 2) & ($1$,\allowbreak $3+2\omega$,\allowbreak $2$,\allowbreak $1$,\allowbreak $3+2\omega$,\allowbreak $2$) & $-9-7\omega$ & $1$\\[1pt]
15 & (4,\allowbreak 2,\allowbreak 2,\allowbreak 2,\allowbreak 2,\allowbreak 2) & ($1$,\allowbreak $2$,\allowbreak $2$,\allowbreak $2$,\allowbreak $2+\omega$,\allowbreak $6+4\omega$) & $-6-6\omega^\dagger$ & $\tfrac{5}{4}$\\[1pt]
16 & (2,\allowbreak 2,\allowbreak 2,\allowbreak 2,\allowbreak 2,\allowbreak 2) & ($2$,\allowbreak $1$,\allowbreak $4+2\omega$,\allowbreak $2$,\allowbreak $1$,\allowbreak $4+2\omega$) & $-611-469\omega$ & $1$\\[1pt]
17 & (6,\allowbreak 2,\allowbreak 2,\allowbreak 2,\allowbreak 2,\allowbreak 2,\allowbreak 2) & ($6+4\omega$,\allowbreak $4+2\omega$,\allowbreak $18+8\omega$,\allowbreak $2$,\allowbreak $2$,\allowbreak $18+8\omega$,\allowbreak $4+2\omega$) & $-2040-1566\omega$ & $\tfrac{11}{6}$\\[1pt]
18 & (4,\allowbreak 2,\allowbreak 2,\allowbreak 2,\allowbreak 4,\allowbreak 2,\allowbreak 2,\allowbreak 2) & ($2$,\allowbreak $1$,\allowbreak $3+2\omega$,\allowbreak $2$,\allowbreak $2$,\allowbreak $1$,\allowbreak $3+2\omega$,\allowbreak $2$) & $-2\omega^\dagger$ & $\tfrac{5}{2}$\\[1pt]
19 & (3,\allowbreak 2,\allowbreak 2,\allowbreak 3,\allowbreak 3,\allowbreak 2,\allowbreak 2,\allowbreak 3) & ($2$,\allowbreak $2$,\allowbreak $8+2\omega$,\allowbreak $2$,\allowbreak $2$,\allowbreak $2$,\allowbreak $8+2\omega$,\allowbreak $2$) & $-14-12\omega$ & $\tfrac{8}{3}$\\[1pt]
20 & (4,\allowbreak 2,\allowbreak 2,\allowbreak 2,\allowbreak 4,\allowbreak 2,\allowbreak 2,\allowbreak 2) & ($1$,\allowbreak $2$,\allowbreak $2$,\allowbreak $2$,\allowbreak $1$,\allowbreak $2$,\allowbreak $2$,\allowbreak $2$) & $-2-2\omega^\dagger$ & $\tfrac{5}{2}$\\[1pt]
21 & (2,\allowbreak 2,\allowbreak 2,\allowbreak 2,\allowbreak 2,\allowbreak 2,\allowbreak 2,\allowbreak 2) & ($2+\omega$,\allowbreak $1$,\allowbreak $2$,\allowbreak $6+4\omega$,\allowbreak $2+\omega$,\allowbreak $1$,\allowbreak $2$,\allowbreak $6+4\omega$) & $-426-327\omega$ & $2$\\[1pt]
22 & (4,\allowbreak 2,\allowbreak 2,\allowbreak 2,\allowbreak 2,\allowbreak 2,\allowbreak 2,\allowbreak 2) & ($2$,\allowbreak $1$,\allowbreak $6+4\omega$,\allowbreak $11+8\omega$,\allowbreak $3$,\allowbreak $22+16\omega$,\allowbreak $4+2\omega$,\allowbreak $9+5\omega$) & $-6-9\omega^\dagger$ & $\tfrac{9}{4}$\\[1pt]
23 & (3,\allowbreak 2,\allowbreak 2,\allowbreak 2,\allowbreak 3,\allowbreak 2,\allowbreak 2,\allowbreak 2) & ($6+4\omega$,\allowbreak $6+4\omega$,\allowbreak $2$,\allowbreak $2$,\allowbreak $6+4\omega$,\allowbreak $6+4\omega$,\allowbreak $2$,\allowbreak $2$) & $-216-166\omega$ & $\tfrac{7}{3}$\\[1pt]
24 & (4,\allowbreak 2,\allowbreak 2,\allowbreak 2,\allowbreak 2,\allowbreak 2,\allowbreak 2,\allowbreak 2) & ($2$,\allowbreak $1$,\allowbreak $22+14\omega$,\allowbreak $3+2\omega$,\allowbreak $4+\omega$,\allowbreak $6$,\allowbreak $8+2\omega$,\allowbreak $2+\omega$) & $15-9\omega^\dagger$ & $\tfrac{9}{4}$\\[1pt]
25 & (2,\allowbreak 2,\allowbreak 2,\allowbreak 2,\allowbreak 2,\allowbreak 2,\allowbreak 2,\allowbreak 2,\allowbreak 2) & ($3$,\allowbreak $2$,\allowbreak $6+4\omega$,\allowbreak $4+2\omega$,\allowbreak $6+4\omega$,\allowbreak $2$,\allowbreak $6+4\omega$,\allowbreak $4+2\omega$,\allowbreak $1$) & $-852-654\omega$ & $\tfrac{5}{2}$\\[1pt]
26 & (4,\allowbreak 2,\allowbreak 2,\allowbreak 2,\allowbreak 2,\allowbreak 4,\allowbreak 2,\allowbreak 2,\allowbreak 2,\allowbreak 2) & ($2$,\allowbreak $1$,\allowbreak $10+6\omega$,\allowbreak $6+4\omega$,\allowbreak $38+28\omega$,\allowbreak $2$,\allowbreak $1$,\allowbreak $10+6\omega$,\allowbreak $6+4\omega$,\allowbreak $38+28\omega$) & $3-6\omega^\dagger$ & $\tfrac{7}{2}$\\[1pt]
27 & (6,\allowbreak 2,\allowbreak 2,\allowbreak 2,\allowbreak 2,\allowbreak 6,\allowbreak 2,\allowbreak 2,\allowbreak 2,\allowbreak 2) & ($6$,\allowbreak $2$,\allowbreak $2$,\allowbreak $6$,\allowbreak $10+4\omega$,\allowbreak $6$,\allowbreak $2$,\allowbreak $2$,\allowbreak $6$,\allowbreak $10+4\omega$) & $-750-576\omega$ & $\tfrac{11}{3}$\\[1pt]
28 & (2,\allowbreak 2,\allowbreak 2,\allowbreak 2,\allowbreak 2,\allowbreak 2,\allowbreak 2,\allowbreak 2,\allowbreak 2,\allowbreak 2) & ($2$,\allowbreak $22+16\omega$,\allowbreak $4+2\omega$,\allowbreak $22+16\omega$,\allowbreak $2$,\allowbreak $2$,\allowbreak $22+16\omega$,\allowbreak $4+2\omega$,\allowbreak $22+16\omega$,\allowbreak $2$) & $-26-22\omega$ & $3$\\[1pt]
29 & (2,\allowbreak 2,\allowbreak 2,\allowbreak 2,\allowbreak 2,\allowbreak 2,\allowbreak 2,\allowbreak 2,\allowbreak 2,\allowbreak 2) & ($1$,\allowbreak $19+14\omega$,\allowbreak $2$,\allowbreak $5+3\omega$,\allowbreak $4+2\omega$,\allowbreak $1$,\allowbreak $19+14\omega$,\allowbreak $2$,\allowbreak $5+3\omega$,\allowbreak $4+2\omega$) & $-61-47\omega$ & $3$\\[1pt]
30 & (2,\allowbreak 2,\allowbreak 2,\allowbreak 2,\allowbreak 2,\allowbreak 2,\allowbreak 2,\allowbreak 2,\allowbreak 2,\allowbreak 2,\allowbreak 2,\allowbreak 2) & ($2$,\allowbreak $4+\omega$,\allowbreak $4+2\omega$,\allowbreak $8+2\omega$,\allowbreak $1$,\allowbreak $11+7\omega$,\allowbreak $2$,\allowbreak $4+\omega$,\allowbreak $4+2\omega$,\allowbreak $8+2\omega$,\allowbreak $1$,\allowbreak $11+7\omega$) & $-32-25\omega$ & $4$\\[1pt]
31 & (2,\allowbreak 2,\allowbreak 2,\allowbreak 2,\allowbreak 2,\allowbreak 2,\allowbreak 2,\allowbreak 2,\allowbreak 2,\allowbreak 2,\allowbreak 2,\allowbreak 2) & ($18+10\omega$,\allowbreak $1$,\allowbreak $22+16\omega$,\allowbreak $3+2\omega$,\allowbreak $11+8\omega$,\allowbreak $2$,\allowbreak $18+10\omega$,\allowbreak $1$,\allowbreak $22+16\omega$,\allowbreak $3+2\omega$,\allowbreak $11+8\omega$,\allowbreak $2$) & $-2913-2236\omega$ & $4$\\[1pt]
32 & (2,\allowbreak 2,\allowbreak 6,\allowbreak 2,\allowbreak 2,\allowbreak 2,\allowbreak 2,\allowbreak 2,\allowbreak 6,\allowbreak 2,\allowbreak 2,\allowbreak 2) & ($2$,\allowbreak $18+2\omega$,\allowbreak $4+2\omega$,\allowbreak $6+4\omega$,\allowbreak $4+2\omega$,\allowbreak $18+2\omega$,\allowbreak $2$,\allowbreak $18+2\omega$,\allowbreak $4+2\omega$,\allowbreak $6+4\omega$,\allowbreak $4+2\omega$,\allowbreak $18+2\omega$) & $-1266-972\omega$ & $\tfrac{14}{3}$\\[1pt]
33 & (2,\allowbreak 2,\allowbreak 2,\allowbreak 2,\allowbreak 2,\allowbreak 2,\allowbreak 2,\allowbreak 2,\allowbreak 2,\allowbreak 2,\allowbreak 2,\allowbreak 2) & ($2$,\allowbreak $10+4\omega$,\allowbreak $4+2\omega$,\allowbreak $2$,\allowbreak $10+4\omega$,\allowbreak $4+2\omega$,\allowbreak $2$,\allowbreak $10+4\omega$,\allowbreak $4+2\omega$,\allowbreak $2$,\allowbreak $10+4\omega$,\allowbreak $4+2\omega$) & $-2-10\omega$ & $4$\\[1pt]
34 & (2,\allowbreak 2,\allowbreak 2,\allowbreak 2,\allowbreak 2,\allowbreak 2,\allowbreak 2,\allowbreak 2,\allowbreak 2,\allowbreak 2,\allowbreak 2,\allowbreak 2,\allowbreak 2,\allowbreak 2) & ($3+2\omega$,\allowbreak $2$,\allowbreak $6$,\allowbreak $2$,\allowbreak $6$,\allowbreak $1$,\allowbreak $2+\omega$,\allowbreak $3+2\omega$,\allowbreak $2$,\allowbreak $6$,\allowbreak $2$,\allowbreak $6$,\allowbreak $1$,\allowbreak $2+\omega$) & $-78-60\omega$ & $5$\\[1pt]
35 & (2,\allowbreak 2,\allowbreak 2,\allowbreak 2,\allowbreak 2,\allowbreak 2,\allowbreak 2,\allowbreak 2,\allowbreak 2,\allowbreak 2,\allowbreak 2,\allowbreak 2,\allowbreak 2,\allowbreak 2) & ($2$,\allowbreak $6+4\omega$,\allowbreak $1$,\allowbreak $2$,\allowbreak $6+4\omega$,\allowbreak $2$,\allowbreak $6+4\omega$,\allowbreak $2$,\allowbreak $6+4\omega$,\allowbreak $1$,\allowbreak $2$,\allowbreak $6+4\omega$,\allowbreak $2$,\allowbreak $6+4\omega$) & $-2160-1658\omega$ & $5$\\[1pt]
36 & (3,\allowbreak 4,\allowbreak 2,\allowbreak 2,\allowbreak 2,\allowbreak 2,\allowbreak 2,\allowbreak 3,\allowbreak 4,\allowbreak 2,\allowbreak 2,\allowbreak 2,\allowbreak 2,\allowbreak 2) & ($2$,\allowbreak $2$,\allowbreak $1$,\allowbreak $3+2\omega$,\allowbreak $10+6\omega$,\allowbreak $1$,\allowbreak $12+2\omega$,\allowbreak $2$,\allowbreak $2$,\allowbreak $1$,\allowbreak $3+2\omega$,\allowbreak $10+6\omega$,\allowbreak $1$,\allowbreak $12+2\omega$) & $9-5\omega^\dagger$ & $\tfrac{35}{6}$\\[1pt]
37 & (2,\allowbreak 2,\allowbreak 2,\allowbreak 2,\allowbreak 2,\allowbreak 2,\allowbreak 2,\allowbreak 2,\allowbreak 2,\allowbreak 2,\allowbreak 2,\allowbreak 2,\allowbreak 2,\allowbreak 2) & ($2+\omega$,\allowbreak $6+\omega$,\allowbreak $1$,\allowbreak $6+4\omega$,\allowbreak $2+\omega$,\allowbreak $2$,\allowbreak $5+3\omega$,\allowbreak $2+\omega$,\allowbreak $6+\omega$,\allowbreak $1$,\allowbreak $6+4\omega$,\allowbreak $2+\omega$,\allowbreak $2$,\allowbreak $5+3\omega$) & $-5073-3894\omega$ & $5$\\[1pt]
38 & (2,\allowbreak 2,\allowbreak 2,\allowbreak 2,\allowbreak 2,\allowbreak 2,\allowbreak 2,\allowbreak 2,\allowbreak 2,\allowbreak 2,\allowbreak 2,\allowbreak 2,\allowbreak 2,\allowbreak 2,\allowbreak 2,\allowbreak 2) & ($4+2\omega$,\allowbreak $6+\omega$,\allowbreak $2$,\allowbreak $3$,\allowbreak $5+3\omega$,\allowbreak $6+4\omega$,\allowbreak $19+14\omega$,\allowbreak $1$,\allowbreak $4+2\omega$,\allowbreak $6+\omega$,\allowbreak $2$,\allowbreak $3$,\allowbreak $5+3\omega$,\allowbreak $6+4\omega$,\allowbreak $19+14\omega$,\allowbreak $1$) & $-465-357\omega$ & $6$\\[1pt]
39 & (4,\allowbreak 2,\allowbreak 2,\allowbreak 2,\allowbreak 2,\allowbreak 2,\allowbreak 2,\allowbreak 2,\allowbreak 2,\allowbreak 4,\allowbreak 2,\allowbreak 2,\allowbreak 2,\allowbreak 2,\allowbreak 2,\allowbreak 2,\allowbreak 2,\allowbreak 2) & ($2$,\allowbreak $1$,\allowbreak $4+2\omega$,\allowbreak $9+2\omega$,\allowbreak $2$,\allowbreak $62+46\omega$,\allowbreak $6+4\omega$,\allowbreak $8+5\omega$,\allowbreak $3$,\allowbreak $2$,\allowbreak $1$,\allowbreak $4+2\omega$,\allowbreak $9+2\omega$,\allowbreak $2$,\allowbreak $62+46\omega$,\allowbreak $6+4\omega$,\allowbreak $8+5\omega$,\allowbreak $3$) & $3-9\omega^\dagger$ & $\tfrac{15}{2}$\\[1pt]
\bottomrule
\end{longtable}

}

\subsection{Code and data}\label{sec:code}
All computations were done with our own code: Python~3 with exact arithmetic in $\Oo$
implemented directly, PARI/GP for the independent re-check, and Lean~4 with Mathlib for the
formal part. Implementation details that the text does not depend on:
\begin{itemize}
\item \emph{Division.} The implementation divides by rounding (Remark~\ref{rem:rounding})
  and checks $\lvert N(x-qy)\rvert<\lvert N(y)\rvert$ at every division, stopping with an
  error otherwise, so its results do not depend on the Euclidean bound. The bound holds
  for $D\in\{2,3,5,13\}$ but not for the other norm-Euclidean fields with \hNeg,
  $D\in\{17,29,37,41,73\}$.
\item \emph{Angles.} For each $m$ of Lemma~\ref{lem:gamma}, the element $c=\gamma(m)-2$ of
  $\Oo$ is confirmed by the exact test $C_m(c)=2$ and $C_j(c)\ne2$ for $0<j<m$, with
  $C_0=2$, $C_1=c$, $C_{j+1}=cC_j-C_{j-1}$, which characterises $c=2\cos(2\pi k/m)$ with
  $\gcd(k,m)=1$; among the conjugates that pass, the one with $\mathrm{id}(c)\ge\sigma(c)$
  is selected by an exact sign test.
\item \emph{Submodules.} The enumeration of $\mathfrak p$-primary submodules
  (Section~\ref{sec:candidates}) returns, for every module type that occurs over the three
  rings and for all types with exponents at most $3$ at the small primes, pairwise distinct
  lattices, exactly as many as Birkhoff's formula \cite{Birkhoff1935,Butler1994} gives.
\end{itemize}
The data comprise, for each field, every candidate lattice with its certificate, the
classes with their members and the isometries between them, and the full class lists with
Gram matrices (\texttt{data/supplement/}); \texttt{DISCREPANCIES.md} records each difference
from the literature with its evidence, and the repository's \texttt{README.md} lists the
Lean names of the formalised results and the details of the AlVin runs. Code and data are
in the accompanying repository
\url{https://github.com/johnamcleod/reflective-lattices-real-quadratic}, commit
\texttt{f2976a7}.

\section*{Acknowledgements}
The programs, the Lean development and drafts of this text were written with the help
of Claude (Anthropic), an AI assistant, working under the author's direction. The author
is responsible for the content.
\bibliographystyle{amsplain}
\bibliography{refs,extra}
\end{document}